\documentclass[a4paper,12pt]{amsart}

\usepackage{array}
\usepackage[utf8]{inputenc}
\usepackage[english]{babel}
\usepackage{lmodern}
\usepackage{amssymb,mathtools}

\usepackage[left=2.5cm,paperwidth=21cm,right=2.5cm,paperheight=29.7cm,textheight=23.5cm,top=2.5cm]{geometry}

\usepackage{tikz}
\usetikzlibrary{matrix,quotes,cd,decorations.markings}

\usepackage{enumitem} 
\usepackage{hyperref} 
\hypersetup{hidelinks,colorlinks,citecolor={blue!70!black},urlcolor=black,linkcolor={green!70!black}}

\usepackage[noabbrev]{cleveref} 

\usepackage{xfrac} 
\usepackage[page]{appendix} 

\title{A rationally connected variety with non-trivial Griffiths group}
\author{Jan Lange}
\address{School of Mathematical and Physical Sciences, University of Sheffield, S37RH, Sheffield, UK.}
\email{\href{mailto:j.lange@sheffield.ac.uk}{j.lange@sheffield.ac.uk}}

\date{December 8, 2026}

\newtheorem{theorem}{Theorem}[section]
\AddToHook{env/theorem/begin}{\crefalias{section}{theorem}}
\newtheorem{proposition}[theorem]{Proposition}
\AddToHook{env/proposition/begin}{\crefalias{theorem}{proposition}}
\newtheorem{corollary}[theorem]{Corollary}
\AddToHook{env/corollary/begin}{\crefalias{theorem}{corollary}}
\newtheorem{lemma}[theorem]{Lemma}
\AddToHook{env/lemma/begin}{\crefalias{theorem}{lemma}}

\theoremstyle{definition}
\newtheorem{definition}[theorem]{Definition}
\AddToHook{env/definition/begin}{\crefalias{theorem}{definition}}
\newtheorem{remark}[theorem]{Remark}
\AddToHook{env/remark/begin}{\crefalias{theorem}{remark}}

\newcolumntype{C}{>{$}c<{$}}

\DeclareMathOperator{\blowup}{Bl}
\DeclareMathOperator{\CH}{CH}
\DeclareMathOperator{\charac}{char}

\DeclareMathOperator{\cycleclass}{cl}
\DeclareMathOperator{\Frac}{Frac}

\DeclareMathOperator{\Griff}{Griff}

\DeclareMathOperator{\Ima}{Im}

\DeclareMathOperator{\Pic}{Pic}
\DeclareMathOperator{\pr}{pr}

\DeclareMathOperator{\refspec}{rsp}
\DeclareMathOperator{\Spec}{Spec}
\DeclareMathOperator{\specialization}{sp}

\DeclareRobustCommand\longtwoheadrightarrow{\relbar\joinrel\twoheadrightarrow}

\newcommand{\Z}{\mathbb{Z}}
\newcommand{\Q}{\mathbb{Q}}

\newcommand{\C}{\mathbb{C}}

\newcommand{\aff}{\mathbb{A}}
\newcommand{\CP}{\mathbb{P}}

\allowdisplaybreaks

\numberwithin{equation}{section}

\begin{document}

    \begin{abstract}
        We construct a smooth complex projective rationally connected fivefold, which is a Mori fibre space over $\CP^4$, with non-trivial Griffiths group in codimension $3$ modulo $2$.
        A key ingredient is a refined specialization map, which is inspired by work of Pavic--Schreieder.
    \end{abstract}

    \maketitle

    \section{Introduction}

    Let $X$ be a smooth projective complex variety. Then the Griffiths group $\Griff^i(X)$ measures the difference between homological and algebraic equivalence of codimension-$i$ cycles on $X$; more precisely
    $$
        \Griff^i(X) \coloneq \ker \left(\cycleclass \colon Z^i(X) \longrightarrow H^{2i}(X,\Z)\right)/\sim_{\text{alg}}
    $$
    is the quotient of the group of homologically trivial codimension-$i$ cycles modulo algebraic equivalence.
    Griffiths \cite{Griffith} showed that $\Griff^2(X_5)$ is non-trivial for a general complex quintic threefold $X_5$. 
    Building on Griffiths's result, Clemens \cite{Clemens} showed via a degeneration argument that $\Griff^2(X_5) \otimes \Q$ is not a finite-dimensional $\Q$-vector space. 
    Voisin \cite{Voisin-CY3-94,Voisin-CY3} showed that $\Griff^2(X) \otimes \Q$ is not a finite-dimensional $\Q$-vector space for general Calabi-Yau threefolds, see \cite[Theorem 4]{Voisin-CY3}.
    The group $\Griff^2(A)/l$ is infinite for a very general abelian threefold $A$ and for every integer $l \geq 2$ by work of Totaro \cite{Totaro-CHmod2}, which improves earlier results of Schoen \cite{Schoen} and Rosenschon-Srinivas \cite{Rosenschon-Srinivas}.
    For rationally connected varieties, Bloch--Srinivas showed that $\Griff^2$ is always trivial.

    \begin{theorem}[{\cite{Bloch-Srinivas}, \cite[Theorem 3.21]{Voisin-BirInvDoD}}]\label{thm:BlochSrinivas-RC}
        A smooth projective complex variety $X$ with $\CH_0(X) \cong \Z$ satisfies $\Griff^2(X) = 0$.
    \end{theorem}

    In particular, all Griffiths groups $\Griff^i$ of rationally connected $3$-folds are trivial.
    Schreieder showed in \cite[Corollary 9.2]{Schreieder-Griffith} that there exists a smooth projective fivefold such that any smooth projective variety in its birational equivalence class has trivial Chow group of zero-cycles and non-trivial $\Griff^3$.
    The blow-up formula for Chow groups implies that the blow-up of a rationally connected fivefold along a subvariety with non-trivial $\Griff^2$, e.g.\ a quintic threefold, has non-trivial $\Griff^3$.
    We provide an example of a Mori fibre space over $\CP^4$ with non-trivial $\Griff^3$.

    \begin{theorem}\label{thm:intro-5fold}
        There exists a smooth projective complex rationally connected fivefold $X$ such that $X$ is a Mori fibre space over $\CP^4$ and satisfies $\Griff^3(X)/2 \neq 0$.
    \end{theorem}

    In fact, the fivefold is a smooth hypersurface of bidegree $(6,2)$ in $\CP^4 \times \CP^2$, see \Cref{thm:Griff-RC5fold}.
    The key input is a non-trivial algebraic cycle on a smooth $(4,2)$-hypersurface in $\CP^3 \times \CP^1$. This allows us to also prove the following result.

    \begin{proposition}\label{prop:3fold-CH1mod2}
        For every $d \geq 6$, there exists a smooth complex three-dimensional hypersurface $X$ in $\CP^4$ of degree $d$ containing two lines, whose difference is non-zero in $\Griff^2(X)/2$.
    \end{proposition}

    A more precise version is stated in \Cref{cor:3foldhypers}.
    A conjecture of Griffiths--Harris \cite{Griffith-Harris} predicts that $\Griff^2(X_d) = 0$ for a (very) general complex hypersurface of degree $d \geq 6$ in $\CP^4$.
    It is known that $\Griff^2(X_d)$ is torsion-free for very general ones by \cite[Corollary 1.5]{PR-Lefschetz}.
    We note that a very general complex hypersurface of degree $d \geq 6$ in $\CP^4$ does not contain any lines.

    The Griffiths group $\Griff_1$ of one-cycles on smooth projective complex varieties is a stable birational invariant, see for instance \cite[Proposition 2.30]{Voisin-BirInvDoD}.
    Recent work of Hu--Wu \cite[Theorem 3.2]{Hu-Wu} and of Tian--Xu \cite[Corollary 1.8]{Tian-Xu} show that $\Griff_1$ is trivial for smooth projective complex rationally connected varieties. 
    The case of Fano complete intersections of Fano index at least $2$ was shown earlier by Tian--Zong, see \cite[Remark 6.4]{Tian-Zong}.
    To illustrate the degeneration argument, we provide an example over a finitely generated non-closed field with non-zero $\CH_1/2$, see also \Cref{prop:doublecover-nonzero-CH1}.

    \begin{theorem}\label{prop:intro-4fold-nonclosed}
        Let $k$ be an algebraically closed field of characteristic different from $2$. 
        Then there exists a double cover $X'$ of $\CP^3 \times \CP^1$ branched along a smooth $(6,6)$-divisor over $k(\CP^4)$ with a non-trivial one-cycle $\alpha \in \CH_1(X')/2$.
        If $k(\CP^4) \subset \C$, then the base-change $\alpha_{\C} \in \CH_1(X'_\C)$ is homologically trivial.
    \end{theorem}
    
    Krylov showed that the very general such fourfold over $\C$ is not birational to any Fano variety, see \cite[Theorem 1.2 (i)]{Krylov}. 
    We note that the cycle $\alpha \in \CH_1(X')$ is algebraically equivalent to $0$, if the characteristic of $k$ is $0$.
    Indeed, it suffices by a recent result of Koll\'ar--Tian \cite[Theorem 6]{Kollar-Tian} that $\alpha_{\C}$ is algebraically equivalent to $0$. Since the Griffiths group of one-cycles is trivial,  this is equivalent to $\alpha_{\C}$ being homologically trivial.

    \subsection{Outline of the strategy}

    The key input is a refined version of Fulton's specialization map, which has been introduced for zero-cycles in the context of rationality problems in \cite{PS23};
    further improvements have been made in \cite{LS25}.
    We use such a refined specialization map for higher dimensional cycles.
    Recall that Fulton \cite[\S 20.3]{Fulton} defines for a separated scheme of finite type $\mathcal{X}$ over a discrete valuation ring with special fibre $X$ and generic fibre $X_\eta$ a specialization map
    $$
        \specialization \colon \CH_l(X_\eta) \longrightarrow \CH_l(X).
    $$
    This map sends the cycle $[V]$ associated to a closed (irreducible) subvariety $V$ of $X_\eta$ to the intersection of the closure $\overline{V}$ in $\mathcal{X}$ with the Cartier divisor $X$.
    If the irreducible components of the special fibre are Cartier, e.g.\ if $\mathcal{X}$ is strictly semi-stable (\Cref{def:strictlysemistable}), then we can consider the intersection with all irreducible components.
    This leads to a natural refinement of Fulton's specialization map, see \Cref{sec:ref-spec} for details.

    We face the following problem in applications of the (refined) specialization map. 
    Does a given non-trivial algebraic cycle on the special fibre of a (strictly semi-stable) degeneration lift to an algebraic cycle on the generic fibre?
    Hensel's lemma provides an easy criterion for the liftability of zero-cycles. 
    The question for higher-dimensional algebraic cycles is more delicate.
    We circumvent this problem by carefully constructing a degeneration where the non-trivial cycle lifts, see \Cref{thm:Nfold-nontrivial-CH1}.
    Our construction uses Bertini-type theorems from \cite{Kleiman-Altman-Bertini} to find smooth varieties containing given subvarieties.

    We sketch the argument for the rationally connected $5$-fold in \Cref{thm:intro-5fold}.
    First, we construct an affine sextic threefold containing two lines whose difference is non-zero in the Chow group of one-cycles modulo $2$, see \Cref{cor:sextic-CH1-open}. 
    This boils down to an elementary intersection number computation on a smooth compactification of the affine sextic threefold.
    Then we consider a degeneration of an affine septic fourfold into a union of two varieties isomorphic to $\aff^4$ intersecting along the affine sextic threefold from above. 
    We choose the degeneration such that the two lines lift to a non-zero algebraic cycle on the septic fourfold $Y^\circ$ over the field $\C(\aff^1)$; this uses the refined specialization map.
    The variety $Y^\circ$ gives rise to an affine hypersurface in $\aff^6_\C$, which in fact is an open subscheme of a bidegree $(6,2)$ hypersurface in $\CP^4 \times \CP^2$. 
    The non-zero one-cycle on $Y^\circ$ implies that the Griffith group of the bidegree $(6,2)$ hypersurface in $\CP^4 \times \CP^2$ is non-zero.

    \Cref{sec:Preliminaries} discusses some preliminaries on strictly semi-stable models, algebraic equivalence, and Fulton's specialization map. A refinement of Fulton's specialization map is discussed in \Cref{sec:ref-spec}. \Cref{sec:Bertini-type} contains a collection of Bertini-type results, which are variants of the ones appearing in \cite{Kleiman-Altman-Bertini}. 
    The last three sections give the constructions and proofs for the main results: \Cref{sec:3folds} discusses the Griffiths group for three-dimensional hypersurfaces. 
    The main construction and the example of a rationally connected fivefold are contained in \Cref{sec:RC5fold}. \Cref{sec:RC4fold} contains the proof of \Cref{prop:intro-4fold-nonclosed} by a slightly different construction starting from a special quartic surface.

    \subsection*{Acknowledgement}

    Part of this project started during a stay at the Lodha Mathematical Sciences Institute in Mumbai. 
    I am grateful to the organizers J.-L.\ Colliot-Th\'el\`ene, R.\ Parimala, and F.\ Scavia for the invitation and the Institute for excellent working conditions.
    I would like to thank E.\ Fiammengo, M.\ Paulsen, St.\ Schreieder, E.\ Shinder, F.\ Suzuki, and Z.\ Tian for discussions and comments.
    The author was supported by the UKRI Horizon Europe guarantee award ``Motivic invariants and birational geometry of simple normal crossing degenerations'' EP/Z000955/1.

    \subsection*{AI disclosure}

    The strategy of using a refined specialization map and the form of the degenerations are due to the author.
    ChatGPT-6 Astra was used at early stages of this project for exploration and constructing quartic surfaces with certain properties; this led to considering Bertini-type arguments for the construction of certain polynomials.
    ChatGPT-6.2 Sol was used for literature search and interactive feedback.
    The paper is completely written by the author who takes full responsibility for the content.
    
    \section{Preliminaries}\label{sec:Preliminaries}

    \subsection{DNC models}

    We recall the definitions of strictly semi-stable schemes in the sense of \cite{deJ-semistable,Hartl-semistable} and a variant of the notion of DNC models as used in \cite{BGS}.

    Let $R$ be a discrete valuation ring with perfect residue field $k$ and fraction field $K$.
    We usually denote an $R$-scheme by calligraphic letters as $\mathcal{X}$, $\mathcal{Y}$, or $\mathcal{Z}$. The special fibre is usually denoted by the corresponding Latin letter $X$, $Y$, or $Z$. The generic fibre is denoted with an additional subscript $\eta$, e.g.\ $X_\eta$, $Y_\eta$, or $Z_\eta$.

    \begin{definition}[snc divisor]\label{def:sncdivisor}
        Let $Y$ be a Noetherian regular scheme. An effective Cartier divisor $D \subset Y$ is called an \emph{snc divisor} if for every closed point $p \in D$ there exists a regular system of parameters $x_1,\dots,x_d \in m_p$ and $1 \leq r \leq d$ such that the ideal of $D$ in $\mathcal{O}_{Y,p}$ is cut out by $x_1 \cdots x_r$.
    \end{definition}

    \begin{remark}
        An effective Cartier divisor $D \subset Y$ is an snc divisor if and only if $D$ is reduced, every irreducible component $D_i$ of $D$ is a Cartier divisor in $Y$, and every finite intersection of irreducible components is a regular scheme of the correct codimension in $Y$, see \cite[\href{https://stacks.math.columbia.edu/tag/0BIA}{Tag 0BIA}]{Stacks}.
    \end{remark}

    \begin{definition}[strictly semi-stable scheme]\label{def:strictlysemistable}
        Let $\mathcal{X}$ be an integral flat separated $R$-scheme of finite type. We call $\mathcal{X}$ \emph{strictly semi-stable} if
        \begin{itemize}
            \item the generic fibre $X_\eta \coloneq \mathcal{X} \times_R K$ is smooth over $K$;
            \item the special fibre $\mathcal{X} \times_R k$ is a geometrically reduced snc divisor in $\mathcal{X}$.
        \end{itemize}
    \end{definition}

    Note that $\mathcal{X}$ is automatically regular, see for instance \cite[Remark 1.1.1]{Hartl-semistable}.
    We give a slight generalization of strictly semi-stable schemes, namely DNC models.

    \begin{definition}[DNC model]\label{def:DNCmodel}
        A \emph{DNC model} is a regular flat separated $R$-scheme $\mathcal{X}$ of finite type such that the reduced special fibre is a snc divisor in $\mathcal{X}$. 
        If a smooth $K$-variety $X$ is isomorphic to $\mathcal{X} \times_R K$, we say that $\mathcal{X}$ is a \emph{DNC model of $X$}.
    \end{definition}

    \subsection{Algebraic equivalence}

    We recall the notion of algebraic equivalence from \cite[Definition 10.3]{Fulton} as well as some well-known facts.

    \begin{definition}
        Let $X$ be an algebraic scheme over a field $k$. Two $l$-cycles $\alpha,\beta \in \CH_l(X)$ are \emph{algebraically equivalent}, written $\alpha \sim_{\text{alg}} \beta$, 
        if there exists a non-singular variety $T$, a cycle $\Gamma \in \CH_{l + \dim T}(X \times T)$, and $k$-points $t_0,t_1 \in T(k)$ such that
        $$
            \alpha - \beta = \Gamma_{t_0} - \Gamma_{t_1} \in \CH_l(X).
        $$
        We denote the group of algebraic equivalence classes by $\mathrm{A}(X) \coloneq \CH(X)/\sim_{\text{alg}}$.
    \end{definition}

    \begin{remark}
        We consider this notion only for algebraically closed fields. Then \cite[Example 10.3.2]{Fulton} shows that one may assume that $T$ is a smooth projective curve, see also \cite[Theorem 1]{ACMV} for the same result over perfect fields.
    \end{remark}

    Since the Jacobian of a smooth projective curve over an algebraically closed field is divisible, we have the following well-known lemma, cf.\ \cite[Lemma 7.10]{Bloch-Ogus}.

    \begin{lemma}\label{lem:comparison-CH-A}
        Let $k$ be an algebraically closed field and $X$ be an algebraic scheme over $k$. Then for any integers $l \geq 0$ and $n \geq 1$, we have $\CH_l(X)/n = \mathrm{A}_l(X)/n$.
    \end{lemma}

    \subsection{Fulton's specialization map and Chow groups}

    Let $R$ be a discrete valuation ring with residue field $k$ and fraction field $K$ and let $\mathcal{X}$ be a separated $R$-scheme of finite type and denote the special fibre by $X_0$ and the generic fibre by $X_\eta$. Then Fulton (\cite[\S 20.3]{Fulton}) defines a specialization map:
    \begin{equation}\label{eq:Fulton-specialization}
        \specialization_{\mathcal{X}} \colon \CH_l(X_\eta) \longrightarrow \CH_l(X_0),
    \end{equation}
    which is given by sending a subvariety $W \subset X_\eta$ to $\iota_0^\ast \overline{W}$, where $\iota_0 \colon X_0 \to \mathcal{X}$ is the natural inclusion of the effective Cartier divisor and $\overline{W} \subset \mathcal{X}$ is the closure of $W$ in $\mathcal{X}$.

    \begin{remark}
        Let $\Lambda$ be a commutative ring with $1$. Since $\otimes_{\Z} \Lambda$ is functorial, we obtain also specialization maps
        $$
            \specialization^\Lambda_{\mathcal{X}} \colon \CH_l(X_\eta) \otimes \Lambda \longrightarrow \CH_l(X_0) \otimes \Lambda.
        $$
    \end{remark}

    Throughout this subsection, let $\Lambda$ be a commutative ring with $1$.
    We observe that specialization is compatible with extensions of local rings in the following sense.

    \begin{lemma}\label{lem:specialization-comp-localringext}
        Let $R'/R$ be a local extension of discrete valuation rings. Denote the residue fields of $R$ and $R'$ by $k$ and $L$ and the fraction fields by $K$ and $F$, respectively.
        Let $\mathcal{X}$ be a separated scheme of finite type over $R$. Denote the natural flat morphisms $\mathcal{X}_{F} \to \mathcal{X}_K$ and $\mathcal{X}_{L} \to \mathcal{X}_k$ by $\pi_\eta$ and $\pi_0$, respectively.
        Then we have a commutative diagram
        $$
            \begin{tikzcd}
                \CH_l(\mathcal{X} \times_R K) \otimes \Lambda \arrow[r,"\specialization^{\Lambda}_{\mathcal{X}}"] \arrow[d,"\pi_\eta^\ast"] & \CH_l(X \times_R k) \otimes \Lambda \arrow[d,"\pi_0^\ast"] \\
                \CH_l(\mathcal{X} \times_R F) \otimes \Lambda \arrow[r,"\specialization^\Lambda_{\mathcal{X}_{R'}}"] & \CH_l(X \times_R L) \otimes \Lambda ,
            \end{tikzcd}
        $$
        where $\specialization_{\mathcal{X}}$ and $\specialization_{\mathcal{X}_{R'}}$ are Fulton's specialization map \eqref{eq:Fulton-specialization} for $\mathcal{X}$ and $\mathcal{X}_{R'}$, respectively.
    \end{lemma}

    \begin{remark}
        If $R'$ is a finitely generated $R$-module, then the lemma follows directly from \cite[Proposition 20.3 (b)]{Fulton}.
    \end{remark}

    \begin{proof}
        We prove the statement for $\Lambda = \Z$; the general statement follows by functoriality of the tensor product.
        Since all homomorphisms are linear, it suffices to check commutativity for an irreducible subvariety $V \subset \mathcal{X} \times_R K$. 
        Let $\overline{V} \subset \mathcal{X}$ be the closure of $V$ in $\mathcal{X}$. Then
        $$
            \pi_0^\ast \specialization_{\mathcal{X}}([V]) = \pi_0^\ast [\overline{V} \times_{R} k] = [\overline{V} \times_R L] = [\overline{V} \times_R R' \times_{R'} L] = \specialization_{\mathcal{X}_{R'}}(\pi_\eta^\ast[V]),
        $$
        where we used in the last equality that $\overline{V} \times_R R' \times_{R'} F = V \times_K F$.
    \end{proof}

    \begin{lemma}\label{lem:specialization-basechange}
        Let $\mathcal{X}$ be a separated scheme of finite type over a dvr $R$ with algebraically closed residue field $k$. Denote the fraction field of $R$ by $K$ and its algebraic closure by $F$.
        If $\alpha \in \CH_l(\mathcal{X}_K) \otimes \Lambda$ satisfies $\specialization^\Lambda_{\mathcal{X}}(\alpha) \neq 0 \in \CH_l(\mathcal{X}_k) \otimes \Lambda$, then $\alpha_F \neq 0 \in \CH_l(X_F) \otimes \Lambda$.
    \end{lemma}

    \begin{proof}
        Let $\hat{R}$ be the completion of the local ring $R$ and denote the induced extension of fraction fields by $\hat{K}/K$. 
        Note that the residue field of $\hat{R}$ is also $k$, as $k$ is algebraically closed.
        We denote an algebraic closure of $\hat{K}$ by $\hat{F}$.
        Then there exists a field homomorphism $F \to \hat{F}$ extending the homomorphism $K \to \hat{K} \to \hat{F}$, i.e.\ we have a commutative diagram
        $$
            \begin{tikzcd}
                K \arrow[d] \arrow[r] & \hat{K} \arrow[d] \\
                F \arrow[r] & \hat{F},
            \end{tikzcd}
        $$
        see for instance \cite[Chapter V, Theorem 2.8]{Lang-Algebra}. Since the pullback along flat morphisms is functorial, it suffices to show that $\alpha_{\hat{F}} \neq 0 \in \CH_l(\mathcal{X}_{\hat{F}}) \otimes \Lambda$.
        It further suffices to show that for any finite field extension $\hat{K} \subset F' \subset \hat{F}$, we have \begin{equation}\label{eq:lem:specialization-basechange-reduction}
            \alpha_{F'} \neq 0 \in \CH_l(\mathcal{X}_{F'}) \otimes \Lambda,
        \end{equation}
        as an equality $\alpha_{\hat{F}} = 0$ would hold already over some finite field extension of $\hat{K}$.

        Let $F'/\hat{K}$ be a finite field extension. As $\hat{R}$ is complete, the integral closure $R'$ of $\hat{R}$ in $F'$ is again a discrete valuation ring (with residue field $k$).
        Then \Cref{lem:specialization-comp-localringext} applied to the local ring extension $R'/R$ shows that $$
        \specialization^{\Lambda}_{\mathcal{X}_{R'}}(\alpha_{F'}) = \specialization^\Lambda_{\mathcal{X}}(\alpha) \neq 0 \in \CH_{l}(\mathcal{X}_k) \otimes \Lambda;
        $$
        here we used also that $k$ is algebraically closed.
        Thus, the inequality \eqref{eq:lem:specialization-basechange-reduction} holds.
    \end{proof}

    We recall also the localization exact sequence in a slightly more general form, which follows directly from the right-exactness of the tensor product.

    \begin{proposition}[{\cite[Proposition 1.8]{Fulton}}]\label{prop:localization-exact-seq}
        Let $Y$ be a closed subscheme of an algebraic scheme $X$ over a field $k$ and denote its complement by $U \coloneq X \setminus Y$.
        Then the sequence
        $$
            \CH_l(Y) \otimes_{\Z} \Lambda \overset{i_\ast}{\longrightarrow} \CH_l(X) \otimes_{\Z} \Lambda \overset{j^\ast}{\longrightarrow} \CH_l(U) \otimes_{\Z} \Lambda \longrightarrow 0
        $$
        is exact for all $l \in \Z$, where $i \colon Y \hookrightarrow X$, $j \colon U \hookrightarrow X$ are the natural inclusions.
    \end{proposition}

    \section{A refined specialization map}\label{sec:ref-spec}

    In this section, we provide an improved version of Fulton's specialization map \eqref{eq:Fulton-specialization} in the case of DNC models, see \Cref{def:DNCmodel}.
    Throughout this section, let $R$ be a discrete valuation ring with a perfect residue field $k$ and a fraction field $K$.
    Let $\mathcal{X}$ be a DNC model over a discrete valuation ring $R$  with special fibre $X$ and generic fibre $X_\eta$. 
    Denote the irreducible components of $X$ (with reduced scheme structure) by $X_i$ with $i \in I$.
    Since each $X_i$ is a Cartier divisor in $\mathcal{X}$, there exists a well-defined homomorphism
    $$
        \iota_i^\ast \colon \CH_{l+1}(\mathcal{X}) \longrightarrow \CH_l(X_i),
    $$
    where $\iota_i \colon X_i \hookrightarrow \mathcal{X}$ is the natural inclusion, see \cite[Proposition 2.6, Section 20.1]{Fulton}.
    Recall the localization exact sequence from \cite[Proposition 1.8]{Fulton}
    $$
        \CH_{l+1}(X) \overset{\iota_\ast}{\longrightarrow} \CH_{l+1}(\mathcal{X}) \overset{j^\ast}{\longrightarrow} \CH_{l}(X_\eta) \longrightarrow 0,
    $$
    where $\iota \colon X \hookrightarrow \mathcal{X}$ and $j \colon X_\eta \hookrightarrow \mathcal{X}$ are the natural inclusions.
    Hence, the homomorphism
    $$
        \sum_i \iota_i^\ast \colon \CH_{l+1}(\mathcal{X}) \longrightarrow \bigoplus\limits_{i \in I} \CH_l(X_i)
    $$
    induces a homomorphism
    \begin{equation}\label{eq:ref-specialization}
        \refspec \colon \CH_l(X_\eta) \longrightarrow \bigoplus\limits_{i \in I} \CH_l(X_i)/ \Ima \Phi_\mathcal{X},
    \end{equation}
    where $\Phi_\mathcal{X}$ is the composition $$
        \Phi_\mathcal{X} \colon \CH_{l+1}(X) \overset{\iota_\ast}{\longrightarrow} \CH_{l+1}(\mathcal{X}) \overset{\sum \iota_i^\ast}{\longrightarrow} \bigoplus\limits_{i \in I} \CH_l(X_i).
    $$
    We denote the composition with the projection onto the $\CH_l(X_i)$ factor by $\Phi_{\mathcal{X},X_i}$.

    \begin{remark}
        \begin{enumerate}[label=(\alph*)]
            \item The morphism $\Phi_\mathcal{X}$ was used in \cite{PS23,LS25} for $l = 0$ to obtain an obstruction to a decomposition of the diagonal of the (geometric) generic fibre.
            \item Since intersecting with divisors is commutative by \cite[Corollary 2.4.2]{Fulton}, we see that the image of $\refspec$ is contained in a subgroup of $\bigoplus_i \CH_l(X_i)/ \Ima \Phi_\mathcal{X}$, namely those classes of elements $(\alpha_i)_i \in \bigoplus_i \CH_l(X_i)$ such that
            $$
                \alpha_i \cdot (X_i \cap X_j) = \alpha_j \cdot (X_i \cap X_j) \in \CH_{l-1}(X_i \cap X_j).
            $$
            We omit this in the following to simplify notation and the arguments; as it is not necessary for our application.
            A version of this subgroup is studied under the name prelog Chow ring in \cite{BBG1,BBG2}.
        \end{enumerate}
    \end{remark}

    The homomorphism $\refspec$ is a refined version of Fulton's specialization map in the following sense: Write $[X] = \sum_i a_i [X_i] \in \CH_{\dim X_\eta}(\mathcal{X})$ for some non-negative integers $a_i \in \Z_{\geq 0}$. Then for any $\tilde{\alpha} \in \CH_{l+1}(\mathcal{X})$ the additivity of the intersection product with divisors yields
    $$
        \iota^\ast \tilde{\alpha} = X \cdot \tilde{\alpha} = \sum\limits_{i} a_i (X_i \cdot \tilde{\alpha}) = \sum\limits_{i} a_i \iota_{X_i,X \, \ast}\iota_i^\ast \tilde{\alpha} \in \CH_l(X),
    $$
    where $\iota \colon X \hookrightarrow \mathcal{X}$, $\iota_i \colon X_i \hookrightarrow \mathcal{X}$, and $\iota_{X_i,X} \colon X_i \hookrightarrow X$ are the natural inclusions.

    In particular, we obtain the following commutative diagram
    $$
        \begin{tikzcd}
            \CH_{l+1}(\mathcal{X}) \arrow[r,"\sum_i \iota_i^\ast",swap] \arrow[d,"j^\ast"] \arrow[rr,"\iota^\ast",bend left=10] & \bigoplus_i \CH_l(X_i) \arrow[r,"\sum_{i} a_i \iota_{X_i,X \, \ast}",swap] \arrow[d] & \CH_l(X) \arrow[d,equal] \\
            \CH_l(X_\eta) \arrow[r,"\refspec"] \arrow[rr,"\specialization_{\mathcal{X}}",bend right=10,swap] & \bigoplus_i \CH_l(X_i)/\Ima \Phi \arrow[r,dashed] & \CH_l(X),
        \end{tikzcd}
    $$
    where $\specialization$ is Fulton's specialization map (\cite[\S 20.3]{Fulton}). The dashed arrow is the induced homomorphism on the quotient; this uses that $\iota^\ast \iota_\ast = 0$, as $X$ is a principal Cartier divisor on $\mathcal{X}$. Thus Fulton's specialization map factors through $\refspec$.

    The following lemma provides a useful description of the homomorphisms $\Phi_\mathcal{X}$ in the case $\mathcal{X}$ is a strictly semi-stable $R$-scheme. The lemma itself is an easy consequence of the projection formula for the intersection with (Cartier) divisor, \cite[Proposition 2.3 (c)]{Fulton}.

    \begin{lemma}[{\cite[Lemma 3.1]{PS23}}]\label{lem:Phi-strictly-semi-stable-case}
        Let $\mathcal{X}$ be a strictly semi-stable scheme over $R$. Denote by $\iota_i \colon X_i \hookrightarrow X$ with $i \in I$ the irreducible components of the special fibre $X$. For $i \neq j \in I$, let $\iota_{ij} \colon X_{i} \cap X_j \hookrightarrow X_i$ denote the natural inclusion. Then for any $\gamma = \sum_i \iota_{i \, \ast} \gamma_i \in \CH_l(X)$ with $\gamma_i \in \CH_{l}(X_i)$, we have
        $$
            \Phi_{\mathcal{X},X_j}(\gamma) = \sum\limits_{i \in I\setminus\{j\}} \iota_{ji \, \ast} \iota_{ij}^\ast \gamma_i - \sum\limits_{i \in I\setminus\{j\}} \iota_{ji \, \ast} \iota_{ji}^\ast \gamma_j \in \CH_{l-1}(X_j).
        $$
    \end{lemma}

    \begin{proof}
        The lemma in \emph{loc.\ cit.} is stated only for one-cycles; the argument holds verbatim for all $l$-cycles.
    \end{proof}
    
    We provide a brief analysis in a special situation, which appears later on. The next lemma follows directly from the arguments for instance in \cite[Lemma 4.3]{PS23}.

    \begin{lemma}\label{lem:ref-spec-simplified}
        Let $\mathcal{X}$ be a strictly semi-stable scheme over a discrete valuation ring $R$ with residue field $k$. Assume that the special fibre $X = X_1 \cup X_2 \cup X_3$ consists of three irreducible components $X_1,X_2,X_3$ satisfying the conditions:
        \begin{enumerate}[label=(\roman*)]
            \item $X_1$ and $X_3$ are isomorphic to open subschemes of $\aff^{n}$ with $n \geq 3$; \label{item:X1-X3-CH1-trivial}
            \item \label{item:X1-X3-disjoint sections} $X_2$ is a $\CP^1$-bundle over $X_1 \cap X_2$ such that $X_1 \cap X_2$ and $X_2 \cap X_3$ are disjoint sections. 
        \end{enumerate}
        Then the refined specialization map \eqref{eq:ref-specialization} modulo $2$ simplifies to
        \begin{equation}\label{eq:ref-specialization-simplified}
            \refspec \colon \CH_1(X_\eta)/2 \longrightarrow \CH_1(X_2)/2, \quad [\gamma] \mapsto [\tilde{\gamma} \cdot_{\mathcal{X}} X_2],
        \end{equation}
        where $\tilde{\gamma} \in \CH_2(\mathcal{X})$ is any $2$-cycle which restrict to $\gamma$ on $X_\eta$.
    \end{lemma}

    \begin{proof}
        Note that $\CH_l(X_1) = \CH_l(X_3) = 0$ for $l=1,2$, as $X_1$ and $X_3$ are isomorphic to an open of affine space of dimension at least $3$ by the assumption \ref{item:X1-X3-CH1-trivial}.
        Thus, the refined specialization map from \eqref{eq:ref-specialization} reads
        \begin{equation}\label{eq:lem:ref-spec-simplified-1-reduction}
            \refspec \colon \CH_1(X_\eta) \longrightarrow \CH_1(X_2)/\Ima \Phi_{\mathcal{X},X_2}
        \end{equation}
        and the map $\Phi_{\mathcal{X},X_2}$ simplifies to
        $$
            \Phi_{\mathcal{X},X_2} \colon \CH_2(X_2) \longrightarrow \CH_1(X_2),
        $$
        see also \Cref{lem:Phi-strictly-semi-stable-case}.
        By \ref{item:X1-X3-disjoint sections}, $\pi \colon X_2 \to Z \coloneq X_1 \cap X_2$ is a projective bundle with two disjoint sections $\sigma_i \colon X_2 \cap X_i \to X_2$ ($i = 1,3$). Note that $Z \cong X_2 \cap X_3$. 
        Thus the projective bundle formula for Chow groups yields
        $$
            \CH_1(Z) \oplus \CH_2(Z) \cong \CH_2(X_2), \quad (\gamma_1,\gamma_2) \mapsto \pi^\ast \gamma_1 + \sigma_{1 \, \ast} \gamma_2,
        $$
        see \cite[Theorem 3.3]{Fulton}. We note that the map $\CH_1(Z) \to \CH_2(X_2)$ is canonical, while the map $\CH_2(Z) \to \CH_2(X_2)$ depends on a section. For any $(\gamma_1,\gamma_2) \in \CH_1(Z) \oplus \CH_2(Z)$ we have by \Cref{lem:Phi-strictly-semi-stable-case}
        $$
            \Phi_{\mathcal{X},X_2}(\pi^\ast \gamma_1 + \sigma_{1 \, \ast} \gamma_2) = - \sigma_{1 \, \ast} \gamma_1 - \sigma_{3, \ast} \gamma_1 = -2 \sigma_{1 \, \ast} \gamma_1 \in \CH_1(X_2),
        $$
        where we used in the last equality that $\sigma_{1 \, \ast} \gamma_1$ and $\sigma_{3 \, \ast} \gamma_1$ are rationally equivalent. In particular, we find that the reduction modulo $2$ of \eqref{eq:lem:ref-spec-simplified-1-reduction} gives the desired map \eqref{eq:ref-specialization-simplified}.
    \end{proof}

    \section{Bertini type results}\label{sec:Bertini-type}

    We recall some results of \cite{Kleiman-Altman-Bertini} which we will use throughout the paper to construct polynomials satisfying certain properties.
    Let $X$ be an algebraic scheme over a field $k$ and let $U \subset X$ be a subscheme of $X$. Then we consider for $n \geq 0$ the locally closed subscheme
    $$
        U(\left.\Omega^1_X\right|_U,n)
    $$
    of $U$, whose points $x$ satisfy $\dim_{k(x)} (\Omega^1_{X}(x)) = n$, cf.\ \cite[(5)]{Kleiman-Altman-Bertini}.
    
    \begin{proposition}[{\cite[Proposition 6]{Kleiman-Altman-Bertini}}]\label{prop:KA-Bertini}
        Let $k$ be an infinite field, let $Z$ be a projective $k$-variety. Denote by $J$ the ideal sheaf of a closed subscheme $X \subset Z$. Fix a (not necessarily closed) subscheme $U$ of $X$. Assume that $Z$ is smooth along $U$ and
        \begin{equation}\label{eq:KA-inequality-check}
            \max\limits_n \{\dim U(\left.\Omega^1_X\right|_U,n) + n\} < \dim Z.
        \end{equation}
        If $J(m)$ is generated by a finite-dimensional subspace $V \subset H^0(Z,J(m))$ along $U$ for some $m$, then the intersection of $Z$ with a general section in $V$ is smooth along $U$.
    \end{proposition}

    \begin{proof}
        Under the assumption, \cite[Proposition 6]{Kleiman-Altman-Bertini} shows that a general element $s \in V$ induces an element in $H^0(Z,\Omega^1_Z(m))$ which is nowhere vanishing on $U$.
        Then the zero locus of $s$ is smooth along $U$ by \cite[Theorem 17.12.1]{EGAIV}.
    \end{proof}

    \begin{proposition}[{\cite[Theorem 7]{Kleiman-Altman-Bertini}}]\label{prop:KA-Bertini-explicit-PM}
        Let $k$ be an infinite field, let $Z \subset \CP^M$ be a smooth integral closed $k$-subvariety, and let $X \subset Z$ be a closed subscheme. Assume the estimate,
        \begin{equation}\label{eq:KA-inequality-check-Theorem7}
            \max\limits_n \{\dim X(\Omega^1_X,n) + n\} < \dim(Z).
        \end{equation}
        Denote the ideal sheaf of $X$ in $\CP^M$ by $\mathcal{I}_X$.
        If $\mathcal{I}_X(m)$ is globally generated for some $m$, then a section of $Z$ by a general hypersurface of degree $m+1$ containing $X$ is smooth.
    \end{proposition}

    We also need an effective version of the result for a product of projective spaces.

    \begin{proposition}\label{prop:KA-Bertini-explicit-PnxPm}
        Let $k$ be an infinite field and let $X \subset \CP^N \times \CP^M$ be a closed subscheme and $Z \subset \CP^N \times \CP^M$ a smooth subvariety containing $X$.
        Assume the estimate
        \begin{equation}\label{eq:KA-inequality-check-2}
            \max\limits_n \{\dim X(\Omega^1_X,n) + n\} < \dim(Z).
        \end{equation}
        If the ideal $\mathcal{I}_X$ of $X$ twisted by $\mathcal{O}(d,e)$ is globally generated, then a section of $Z$ by a general bidegree $(d+1,e+1)$ hypersurface containing $X$ is smooth.
    \end{proposition}

    \begin{proof}
        The proof is a straightforward adaptation of the arguments in \cite[Theorem 7]{Kleiman-Altman-Bertini} and is divided into two steps: The first step is to show the smoothness of a general $(d+1,e+1)$-hypersurface section of $Z$ away from $X$, which is a classical Bertini argument. 
        The second step is to show also the smoothness along $X$ via \Cref{prop:KA-Bertini}.

        Let $P \coloneq \CP^N \times \CP^M$ and let $V \coloneq Z \setminus X$. 
        Since $\mathcal{I}_X(d,e)$ is globally generated and $\left.\mathcal{I}_X(d,e)\right|_V$ is an invertible $\mathcal{O}_V$-module, there exists a surjection
        $$
            H^0(P,\mathcal{I}_X(d,e))_V \longtwoheadrightarrow \left.\mathcal{I}_X(d,e)\right|_V.
        $$
        Hence, it defines a morphism $V \to \CP(H^0(P,\mathcal{I}_X(d,e)))$. Together with the embedding $V \hookrightarrow \CP^N \times \CP^M$, we get an embedding
        \begin{equation}\label{eq:KA-Bertini-embedding}
            V \hookrightarrow \CP(H^0(P,\mathcal{I}_X(d,e))) \times P \hookrightarrow 
            \CP(H^0(P,\mathcal{I}_X(d,e)) \otimes H^0(P,\mathcal{O}(1,1))),
        \end{equation}
        where the last embedding is the composition of the two obvious Segre embeddings.
        Note that the morphism is induced by the natural surjection
        $$
            (H^0(P,\mathcal{I}_X(d,e))\otimes H^0(P,\mathcal{O}(1,1)))_V \longtwoheadrightarrow \left.\mathcal{I}_X(d+1,e+1)\right|_V,
        $$
        which factors through $H^0(P,\mathcal{I}_X(d+1,e+1))_V$. Since \eqref{eq:KA-Bertini-embedding} is an embedding, the map $$
            j \colon V \longrightarrow \CP(H^0(P,\mathcal{I}_X(d+1,e+1))),
        $$
        is also an embedding.
        Bertini's theorem shows that a general $(d+1,e+1)$-hypersurface section of $Z$ containing $X$ is smooth away from $X$, see \cite[\href{https://stacks.math.columbia.edu/tag/0FD6}{Tag 0FD6}]{Stacks}.
        
        Moreover, $\mathcal{I}_X(d+1,e+1)$ is globally generated. Then we apply \Cref{prop:KA-Bertini} to the closed subscheme $Z \subset \CP^N \times \CP^M$ considered as a projective variety via the very ample line bundle $\mathcal{O}(d+1,e+1)$ with closed subscheme $X \subset Z$ as above. 
        This yields that a general $(d+1,e+1)$-hypersurface section of $Z$ containing $X$ is also smooth along $X$.
    \end{proof}

    \section{Three-dimensional hypersurfaces}\label{sec:3folds}

    \subsection{A singular complex sextic threefold}

    We construct a (singular) complex sextic threefold $X_0$ containing two lines, which are not algebraically equivalent to each other.
    The key idea is to construct a smooth complex $(4,2)$-hypersurface in $\CP^3 \times \CP^1$ with two different subschemes which have different (co)homology classes. In particular, they are not algebraically equivalent to $0$.
    Such a hypersurface is birational to a (singular) sextic threefold.
    Some care is required to show that the induced class, which will be a difference of two lines, is not algebraically equivalent to $0$.

    We start with the construction of the $(4,2)$-hypersurface in $\CP^3 \times \CP^1$.

    \begin{proposition}\label{prop:existence-42-hypers}
        There exists a smooth complex bidegree $(4,2)$-hypersurface $X'_0$ in $\CP^3 \times \CP^1$ containing the two subschemes
        \begin{equation}\label{eq:def-Lambda12-42hyper}
            \Lambda_1 \coloneq \{y_1 = y_2 = y_3 = 0\}, \qquad \Lambda_2 \coloneq \{y_1 = y_2 = z_1 = 0\} \subset \CP^3 \times \CP^1
        \end{equation}
        such that the divisor $D' \coloneq \{y_0 = 0\} \subset X'_0$ is a smooth complex variety satisfying $\Pic(D') = \Z[H_1] \oplus \Z[H_2]$, where $H_i \subset D'$ are the two hyperplane classes.
    \end{proposition}

    \begin{proof}
        The idea is to construct a polynomial of bidegree $(4,2)$ of the form
        \begin{equation}\label{eq:definition-42-hypers}
            f \coloneq y_0^3 (y_1 f_{0,1} + y_2 f_{0,2} + y_3 f_{0,3}) + f_1 \in \C[y_0,y_1,y_2,y_3,z_0,z_1],
        \end{equation}
        where $f_{0,1},f_{0,2},f_{0,3} \in \C[z_0,z_1]$ are quadratic polynomials and $f_1 \in \C[y_1,y_2,y_3,z_0,z_1]$ is a polynomial of bidegree $(4,2)$ such that the following conditions are satisfied:
        \begin{enumerate}[label=(\roman*)]
            \item $f_{0,3} \in (z_1) \subset \C[z_0,z_1]$ and $f_1 \in (y_1,y_2,y_3z_1) \subset \C[y_1,y_2,y_3,z_0,z_1]$; \label{item:prop:existence42:ideal}
            \item $\gcd(f_{0,i},f_{0,j}) = 1$ for each $i \neq j$ with $i,j \in \{1,2,3\}$; \label{item:prop:existence42:gcd}
            \item the scheme $D' \coloneq \{f_1 = 0\} \subset \CP^2 \times \CP^1$ is a smooth complex variety satisfying $\Pic(D') = \Z[H_1] \oplus \Z[H_2]$ where $H_i \subset D'$ are the two hyperplane sections; \label{item:prop:existence42:Pic}
            \item the scheme $\{y_1 f_{0,1} + y_2 f_{0,2} + y_3 f_{0,3} = f_1 = 0\} \subset \CP^2 \times \CP^1$ is smooth. \label{item:prop:existence42:smoothintersection}
        \end{enumerate}
        If such polynomials $f_{0,1},f_{0,2},f_{0,3}$, and $f_1$ exist, then $f$ as in \eqref{eq:definition-42-hypers} satisfies the conditions of the proposition.
        Indeed, note that $f_0,f_1 \in (y_1,y_2,y_3z_1) \subset \C[y_1,y_2,y_3,z_0,z_1]$ by \labelcref{item:prop:existence42:ideal} and the conditions for the divisor $D'$ are stated in \labelcref{item:prop:existence42:Pic}.
        We check the smoothness of $\{f = 0\} \subset \CP^3 \times \CP^1$ by the Jacobian criterion.
        Consider the partial derivatives of $f$
        $$
            \begin{aligned}
                \partial_{y_0} f &= 3y_0^2 f_0, \\
                \partial_{y_i} f &= y_0^3 f_{0,i} + \partial_{y_i} f_1  \quad &&\text{for } i = 1,2,3, \\
                \partial_{z_j} f &= y_0^3 \partial_{z_j} f_0 + \partial_{z_j} f_1  \quad &&\text{for } j = 0,1,
            \end{aligned}
        $$
        where $f_0 \coloneq y_1 f_{0,1} + y_2 f_{0,2} + y_3 f_{0,3} \in \C[y_1,y_2,y_3,z_0,z_1]$.
        Let $P \coloneq ([a_0:a_1:a_2:a_3],[b_0:b_1])$ be a closed point in the singular locus of $\{f = 0\} \subset \CP^3 \times \CP^1$. We distinguish three cases
        \begin{enumerate}[label=(\alph*)]
            \item If $a_0 = 0$, then $P$ is a singular point of $\{f_1 = 0\} \subset \CP^2 \times \CP^1$, which contradicts \labelcref{item:prop:existence42:Pic};
            \item If $P = ([1:0:0:0],[b_0:b_1])$, then $[b_0:b_1]$ is a zero of $f_{0,1},f_{0,2},f_{0,3}$, which have no common zero by \labelcref{item:prop:existence42:gcd};
            \item We can assume that $a_0 \neq 0$ and at least one of $a_1,a_2,a_3$ is non-zero. Then the vanishing of all partial derivatives of $f$ implies that the matrix
            $$
                \begin{pmatrix}
                    \partial_{y_1} f_0 &  \partial_{y_2} f_0 & \partial_{y_3} f_0 & \partial_{z_0} f_0 & \partial_{z_1} f_0 \\
                    \partial_{y_1} f_1 &  \partial_{y_2} f_1 & \partial_{y_3} f_1 & \partial_{z_0} f_1 & \partial_{z_1} f_1
                \end{pmatrix}
            $$
            has rank less than $2$ at the point $[a_1:a_2:a_3],[b_0:b_1]$ and the polynomials $f_0$ and $f_1$ vanish at that point, which contradicts \labelcref{item:prop:existence42:smoothintersection}.
        \end{enumerate}
        Thus it suffices to construct polynomials $f_{0,1},f_{0,2},f_{0,3},f_{1}$ satisfying conditions \labelcref{item:prop:existence42:ideal,item:prop:existence42:gcd,item:prop:existence42:Pic,item:prop:existence42:smoothintersection}. The polynomials
        $$
            f_{0,1} \coloneq z_0^2 + z_1^2, \quad f_{0,2} \coloneq z_0^2 - z_1^2, \quad f_{0,3} \coloneq z_0z_1 \in \C[z_0,z_1]
        $$
        satisfy clearly condition \labelcref{item:prop:existence42:gcd} and $f_{0,3} \in (z_1) \subset \C[z_0,z_1]$. We see that the polynomial $f_{0} = y_1 f_{0,1} + y_2 f_{0,2} + y_3 f_{0,3}$ is contained in the ideal $I \coloneq (y_1,y_2,y_3z_1) \subset \C[y_1,y_2,y_3,z_0,z_1]$ and defines a smooth hypersurface $W \coloneq \{f_0 = 0\} \subset \CP^2 \times \CP^1$; in fact the latter follows from \labelcref{item:prop:existence42:gcd}. We claim that a very general polynomial $f_1 \in I$ of bidegree $(4,2)$ satisfies the conditions \labelcref{item:prop:existence42:Pic,item:prop:existence42:smoothintersection}. 
        
        Indeed, we show first the smoothness conditions for a general polynomial $f_1 \in I$ by a Bertini-type argument, see \Cref{prop:KA-Bertini-explicit-PnxPm}. 
        We check the conditions in \Cref{prop:KA-Bertini-explicit-PnxPm}.
        Since the ideal $I = (y_1,y_2,y_3z_1)$ defines a closed smooth point, the condition \eqref{eq:KA-inequality-check-2} is clearly satisfied.
        Moreover, the associated ideal sheaf admits a surjection
        $$
            \mathcal{O}_{\CP^2 \times \CP^1}(-1,0)^{\oplus 2} \oplus \mathcal{O}_{\CP^2 \times \CP^1}(-1,-1) \twoheadrightarrow \mathcal{I};
        $$
        in particular we find that $\mathcal{I}(3,1)$ is globally generated. 
        Then \Cref{prop:KA-Bertini-explicit-PnxPm} implies that the schemes
        $$
            \{f_1 = 0\}, \quad \{f_1 = f_0 = 0\} \subset \CP^2 \times \CP^1
        $$
        are smooth over $\C$ for a general $f_1 \in I \subset \C[y_1,y_2,y_3,z_0,z_1]$.
        Here we used that $\{f_0 = 0\} \subset \CP^2 \times \CP^1$ is a smooth surface.

        Note that the condition $\Pic(D') = \Z[H_1] \oplus \Z[H_2]$ is satisfied for a very general hypersurface $D' \subset \CP^2 \times \CP^1$ of bidegree $(4,2)$ by \cite[Theorem 1]{Ravindra-Srinivas}. 
        We note that any bidegree $(4,2)$ hypersurface in $\CP^2 \times \CP^1$ is isomorphic (by a change of coordinates) to one containing the closed point $Q_I$ associated to the ideal $I$.
        In particular there exists $D'$ which contains the closed point $Q_I$ and satisfies $\Pic(D') = \Z[H_1] \oplus \Z[H_2]$.
        Hence, a very general polynomial $f_1 \in I \subset \C[y_1,y_2,y_3,z_0,z_1]$ of bidegree $(4,2)$ satisfies the conditions \labelcref{item:prop:existence42:Pic,item:prop:existence42:smoothintersection}.
    \end{proof}

    \begin{proposition}\label{prop:key-result-CH1-U}
        Let $X'_0 \subset \CP^3_\C \times \CP^1_\C$ be the smooth hypersurface of bidegree $(4,2)$ as in \Cref{prop:existence-42-hypers}. Then for $\Lambda_1, \Lambda_2 \subset X'_0$ as in \eqref{eq:def-Lambda12-42hyper} and  $U_0 \coloneq \{y_0z_0 \neq 0\} \subset X'_0$, we have
        \begin{equation}\label{eq:key-Lambda12-ineq-CH1}
            [\Lambda_1 \cap U_0] - [\Lambda_2 \cap U_0] \neq 0 \in \CH_1(U_0)/2.
        \end{equation}
    \end{proposition}

    The same statement for $X'_0$ instead of $U_0$ follows immediately from the fact that $\Lambda_1, \Lambda_2$ define different cohomology classes. 
    The proposition is a consequence of this, which uses the description of the complement of $U_0$, see \Cref{prop:existence-42-hypers} \labelcref{item:prop:existence42:Pic}.

    \begin{proof}
        The proposition follows by a direct computation of intersection numbers from the description of the complement of $U_0$ in \Cref{prop:existence-42-hypers}.
        
        Let $X'_0 \subset \CP^3_\C \times \CP^1_\C$ be the smooth projective variety as in \Cref{prop:existence-42-hypers} and consider the closed subscheme $D'_0 \coloneq \{y_0 = 0\} \subset X'_0$. 
        We denote the closed subscheme $\{z_0 = 0\} \subset X'_0$ by $S'$. Note that $S'$ is isomorphic to a (potentially singular) quartic surface in $\CP^3_\C$.
        By Fulton's localization exact sequence (\cite[Proposition 1.8]{Fulton}), it suffices to show that
        \begin{equation}\label{eq:key-result-42-reduction}
            [\Lambda_1] - [\Lambda_2] \notin \Ima \left(\CH_1(D'_0)/2 \oplus \CH_1(S')/2 \xrightarrow{(\iota_{D'_0 \, \ast},\ \iota_{S' \, \ast})} \CH_1(X'_0)/2\right),
        \end{equation}
        where $\iota_{D'_0} \colon D'_0 \hookrightarrow X'_0$ and $\iota_{S'} \colon S' \hookrightarrow X'_0$ are the natural closed embeddings.
        \Cref{prop:existence-42-hypers} shows that $\CH_1(D'_0) = \Z [H_1] \oplus \Z [H_2]$, where $H_i \subset D'$ are the two hyperplane classes.
        
        Let $[H'_2] \in \CH_2(X'_0)$ be the hyperplane class induced by the second factor. Then
        $$
            \deg\left((\iota_{D'_0 \, \ast} H_1) \cdot H'_2\right) = 4, \quad
            \deg\left((\iota_{D'_0 \, \ast} H_2) \cdot H'_2\right) = 0 \in \Z.
        $$
        Since the subscheme $S' \subset \CP^3 \times \CP^1$ does not dominate the second factor, we have
        $$
            \deg\left((\iota_{S' \, \ast} \gamma) \cdot H'_2\right) = 0 \in \Z
        $$
        for any one-cycle $\gamma \in \CH_1(S')$.
        On the other hand, for the lines $\Lambda_1$ and $\Lambda_2$ we find
        $$
            \deg\left(\Lambda_1 \cdot H'_2\right) = 1, \quad \deg\left(\Lambda_2 \cdot H'_2\right) = 0 \in \Z,
        $$
        which shows \eqref{eq:key-result-42-reduction} and thus the proposition.
    \end{proof}

    Note that the open $U_0$ is isomorphic to an affine sextic hypersurface in $\aff^4_\C$. Thus taking its closure in $\CP^4_\C$ yields the following corollary.

    \begin{corollary}\label{cor:sextic-CH1-open}
        There exists a complex sextic hypersurface $X_0 \subset \CP^4$ containing the lines \begin{equation}\label{eq:singSextic-def-lines}
            L_1 \coloneq \{x_1 = x_2 = x_3 = 0\}, \quad L_2 \coloneq \{x_1 = x_2 = x_4 = 0\} \subset \CP^4_\C
        \end{equation}
        such that $U_0 \coloneq \{x_0 \neq 0\} \subset X_0$ is smooth and satisfies
        $$
            [L_1 \cap U_0] - [L_2 \cap U_0] \neq 0 \in \CH_1(U_0)/2.
        $$
    \end{corollary}

    \begin{proof}
        Let $U_0 \subset X'_0$ be the open subscheme as in \Cref{prop:key-result-CH1-U}.
        Since $U_0$ is an affine sextic hypersurface in $\aff^4_\C$, its closure $X_0$ in $\CP^4$ is a sextic threefold. Using the identification
        $$
            \Spec \C[y_1,y_2,y_3,z_1] = \aff^4_\C = \Spec \C[x_1,x_2,x_3,x_4],
        $$
        we have an equality $L_i \cap U_0 = \Lambda_i \cap U_0 \subset U_0$ for $i = 1,2$, where $\Lambda_1,\Lambda_2 \subset \CP^3 \times \CP^1$ are as in \eqref{eq:def-Lambda12-42hyper}.
        Thus the closed subscheme $X_0 \subset \CP^4$ contains $L_1$ and $L_2$, as it contains the opens $L_1 \cap U_0$ and $L_2 \cap U_0$.
        The corollary now follows immediately from \Cref{prop:key-result-CH1-U}.
    \end{proof}

    The following lemma is used later on in the proof of \Cref{thm:intro-5fold}.

    \begin{lemma}\label{lem:smoothness-variation-of-singular-sextic-3fold}
        Let $g_0 \in \C[x_0,x_1,x_2,x_3,x_4]$ be a defining equation of the complex variety $X_0$ as in \Cref{cor:sextic-CH1-open}.
        Let $\C(t)/\C$ be a field extension with $t$ transcendental over $\C$.
        Then for any $a \in \C$, the scheme
        $$
            X_{0,a} \coloneq \{g_0(x_0,x_1,x_2,x_3,x_4) + ta x_0^6 = 0\} \subset \CP^{4}_{\C(t)}
        $$
        is smooth away from $\{x_0 = 0\} \subset X_{0,a}$.
    \end{lemma}

    \begin{proof}
        Recall from the proof of \Cref{cor:sextic-CH1-open} that $X_0 \subset \CP^4$ is the closure of the sextic affine hypersurface $U_0 \subset \aff^4$ from \Cref{prop:key-result-CH1-U}.
        Then the open subscheme $\{x_0 \neq 0\} \subset X_{0,a}$ is isomorphic to an open subscheme of 
        $$
            X'_{0,a} \coloneq \{g'_0(y_0,y_1,y_2,y_3,z_0,z_1) + ta y_0^4 z_0^2 = 0\} \subset \CP^{3}_{\C(t)} \times \CP^1_{\C(t)},
        $$
        where $g'_0 \in \C[y_0,y_1,y_2,y_3,z_0,z_1]$ is a defining equation of the hypersurface $X'_0 \subset \CP^3_\C \times \CP^1_\C$ as in \Cref{prop:key-result-CH1-U}.
        $X'_{0,a}$ is smooth over $\C(t)$, as it degenerates via $t \to 0$ to the smooth variety $X'_0$; see \cite[Remark 2.6]{L-Skauli}.
    \end{proof}

    \subsection{Smoothing and three-dimensional hypersurfaces}

    As a first corollary of \Cref{cor:sextic-CH1-open}, we prove \Cref{prop:3fold-CH1mod2} from the introduction. The idea is to use a Lefschetz pencil of the form
    $$
        \{t f + s x_0^{d-6}f_0 = 0\} \subset \CP^4_\C \times \CP^1_\C,
    $$
    where $f$ defines a smooth hypersurface of degree $d \geq 6$ containing the two lines $L_1$ and $L_2$ from \eqref{eq:singSextic-def-lines} and $f_0$ is a defining equation of the sextic hypersurface $X_0$ in \Cref{cor:sextic-CH1-open}. 
    Then we apply Fulton's specialization map to obtain the result.

    \begin{corollary}\label{cor:3foldhypers}
        For every $d \geq 6$, there exists a smooth complex hypersurface $X$ in $\CP^4$ of degree $d$ containing the lines $L_1$ and $L_2$ as in \eqref{eq:singSextic-def-lines} such that
        \begin{equation}\label{eq:L1-L2-hypersurfaceP4}
            [L_1] - [L_2] \neq 0 \in \Griff^2(X)/2.
        \end{equation}
    \end{corollary}

    \begin{proof}
        Let $f_0 \in \C[x_0,x_1,x_2,x_3,x_4]$ be a defining equation of the variety $X_0$ as in \Cref{cor:sextic-CH1-open}.
        A Bertini-type argument (\Cref{prop:KA-Bertini-explicit-PM}) shows that a general polynomial $f \in (x_1,x_2,x_3x_4)  \subset \C[x_0,x_1,x_2,x_3,x_4]$ of degree $d \geq 6$ defines a smooth hypersurface in $\CP^4$.
        Consider the $\C[t]_{(t)}$-scheme $$
            \mathcal{X} \coloneq \{t f - x_0^{d-6} f_0 = 0\} \subset \CP^4_{\C[t]_{(t)}}.
        $$
        We note that the generic fibre $X_\eta$ of $\mathcal{X}$ is smooth,
        as it degenerates via $t^{-1} \to 0$ to a smooth hypersurface; see for instance \cite[Remark 2.6]{L-Skauli}. We observe that the $\C[t]_{(t)}$-schemes
        $$
            \mathcal{L}_1 \coloneq \{x_1 = x_2 = x_3 = 0\}, \quad \mathcal{L}_2 \coloneq \{x_1 = x_2 = x_4 = 0\} \subset \CP^4_{\C[t]_{(t)}}
        $$
        are contained in $\mathcal{X}$, as $f,f_0 \in (x_1,x_2,x_3x_4) \subset \C[x_0,x_1,x_2,x_3,x_4]$. 

        Let $\mathcal{U}$ denote the open subscheme $\{x_0 \neq 0\} \subset \mathcal{X}$; we denote the special fibre by $U_0$ and the generic fibre by $U_\eta$. Note that $U_0$ is the same variety as in \Cref{cor:sextic-CH1-open}. Moreover, the definition of Fulton's specialization, see \eqref{eq:Fulton-specialization}, shows that
        $$
            \specialization^{\Z/2}_{\mathcal{U}}([\mathcal{L}_1 \cap U_\eta] - [\mathcal{L}_2 \cap U_\eta]) = [L_1] - [L_2] \in \CH_1(U_0)/2,
        $$
        which is non-zero by \Cref{cor:sextic-CH1-open}.
        Hence, \Cref{lem:specialization-basechange} implies together with the localization exact sequence (\Cref{prop:localization-exact-seq}) that the geometric generic fibre $X_{\bar{\eta}} \coloneq \mathcal{X} \times_{\C[t]_{(t)}} \overline{\C(t)}$ satisfies 
        $$
            [\mathcal{L}_1 \times_{\mathcal{X}} X_{\bar{\eta}}] - [\mathcal{L}_2 \times_{\mathcal{X}} X_{\bar{\eta}}] \neq 0 \in \CH_1(X_{\bar{\eta}})/2.
        $$
        Since $\overline{C(t)}$ and $\C$ are algebraically closed fields of the same transcendence degree over $\Q$, they are abstractly isomorphic. Using this field isomorphism, we obtain a smooth complex variety $X$ satisfying \eqref{eq:L1-L2-hypersurfaceP4}; this uses that $H_2(X,\Z) \cong H_2(\CP^4,\Z)$ by weak Lefschetz.
    \end{proof}

    \section{A rationally connected fivefold with non-trivial Griffiths group}\label{sec:RC5fold}

    We construct an affine septic hypersurface $Y^\circ$ in $\aff^5$ over the non-closed field $\C(\aff^1)$ containing two lines such that their difference is non-trivial in $\CH_1(Y^\circ)/2$. By spreading $Y^\circ$ out to a hypersurface in $\aff^6_{\C}$ and taking a suitable compactification, we obtain a hypersurface of bidegree $(6,2) \subset \CP^4 \times \CP^2$ with non-trivial Griffiths group in codimension $3$.
    The key input will be the sextic hypersurface with non-trivial $\CH_1/2$ from \Cref{sec:3folds}.
    The idea is to consider a degeneration of the form
    \begin{equation*}
        \mathcal{Y} \coloneq \left\{t^2 h + g x_5 = 0\right\} \subset \CP^5_{k[t]_{(t)}},
    \end{equation*}
    where $k$ is a field and $g,h \in k[x_0,x_1,x_2,x_3,x_4,x_5]$ are homogeneous polynomials of degrees $6$ and $7$, respectively, such that $g$  is irreducible.
    Note that the generic fibre is a septic fourfold, while the special fibre contains a sextic threefold as the intersection of the two irreducible components.
    We will choose this degeneration carefully so that the non-trivial class from \Cref{cor:sextic-CH1-open} lifts to the generic fibre and remains non-zero.

    \subsection{A special type of degeneration}\label{sec:special-degeneration}

    Throughout this subsection, we fix an algebraically closed field $k_0$ and integers $N \geq 3$ and $d,d_0$ satisfying $d \geq d_0 + 1 \geq 3$.
    We also fix two distinct lines $L_1, L_2 \subset \CP^N_{k_0}$ and let $(l_{j,i})_{i \in I} \subset k_0[x_0,x_1,\dots,x_N]$ be a set of defining equations for $L_j$ (with $j = 1,2$).
    Let $g_0 \in k_0[x_0,x_1,\dots,x_N]$ be an irreducible homogeneous polynomial of degree $d_0$ and let $g_1 \in k_0[x_0,x_1,\dots,x_{N+1}]_{d}$ such that
    \begin{equation}\label{eq:definition-g0-g1}
        \begin{aligned}
            g_0 &\in (l_{1,i} : i \in I) \cap (l_{2,i} : i \in I) \subset k_0[x_0,x_1,\dots,x_N], \\ 
            g_1 &\in ((l_{1,i} : i \in I) \cap (l_{2,i} : i \in I)) + (x_{N+1}) \subset k_0[x_0,x_1,\dots,x_N,x_{N+1}],
        \end{aligned}
    \end{equation}
    i.e. $L_1,L_2$ are contained in the subschemes $\{g_0 = 0\} \subset \CP^N$ and $\{g_1 = x_{N+1} = 0\} \subset \CP^{N+1}$.

    Let $k$ be an algebraic closure of a field extension $k_0(\lambda)/k_0$ with $\lambda$ transcendental over $k_0$.
    Then we consider the $k[t]_{(t)}$-scheme $\mathcal{Y} \subset \CP^{N+1}_{k[t]_{(t)}}$ given by the polynomial
    \begin{equation}\label{eq:definition-mathcalY}
        g \coloneq t^2 (\lambda g_1(x_0,\dots,x_N,x_{N+1} + t x_0) + x_0^d) - (g_0(x_0,\dots,x_N) + x_0^{d_0 - 1} x_{N+1})x_0^{d-d_0-1}x_{N+1}
    \end{equation}
    in $k[t]_{(t)}[x_0,\dots,x_{N+1}]$. 
    The special fibre of $\mathcal{Y}$ with reduced scheme-structure consists of at most three irreducible components,
    $$
        \begin{aligned}
        Y_1 &\coloneq \{t = g_0(x_0,\dots,x_N) + x_0^{d_0-1} x_{N+1} = 0\} \subset \mathcal{Y}, \\
        Y_2 &\coloneq \{t = x_{N+1} = 0\} \subset \mathcal{Y}, \\
        Y_3 &\coloneq \{t = x_0 = 0\} \subset \mathcal{Y}.
        \end{aligned}
    $$
    More precisely, $Y_3$ is an irreducible component if and only if $d > d_0 + 1$.
    The intersection $Y_{12} \coloneq Y_1 \cap Y_2$ is the degree $d_0$ hypersurface $\{g_0 = 0\} \subset \CP^N_k$.

    \begin{lemma}\label{lem:family-singular-Nfold-observation-lines}
        The $k[t]_{(t)}$-scheme $\mathcal{Y} \subset \CP^{N+1}$ as in \eqref{eq:definition-mathcalY} contains the lines
        \begin{equation}\label{eq:family-lines-L1-L2}
           \mathcal{L}_1 \coloneq \{x_{N+1} + tx_0 = l_{1,i} = 0 : i \in I\}, \ \mathcal{L}_2 \coloneq \{x_{N+1} + tx_0 = l_{2,i} = 0 : i \in I\} \subset \CP^{N+1}_{k[t]_{(t)}}.
        \end{equation}
    \end{lemma}

   \begin{proof}
        We note that each of the polynomials
        $$
            g_1(x_0,x_1,\dots,x_N,x_{N+1}+tx_0) \quad \text{and} \quad g_0(x_0,x_1,\dots,x_N)
        $$
        in $k[t]_{(t)}[x_0,x_1,\dots,x_{N+1}]$ vanishes on both subschemes $\mathcal{L}_1$ and $\mathcal{L}_2$ by definition, see \eqref{eq:definition-g0-g1}.
        Hence, the defining polynomial of $\mathcal{Y}$ restricted to $\mathcal{L}_1$ and $\mathcal{L}_2$ reads
        $$
            t^2 x_0^{d} - x_0^{d-2} x_{N+1}^2 = x_0^{d-2} (tx_0 + x_{N+1}) (tx_0 - x_{N+1}) = 0,
        $$
        which concludes the proof of the lemma.
   \end{proof}

  The following result is the main result of this section.

   \begin{theorem}\label{thm:Nfold-nontrivial-CH1}
        Let $Y_\eta \subset \CP^{N+1}_{k(t)}$ be the generic fibre of the family $\mathcal{Y} \coloneq \{g= 0\} \subset \CP^{N+1}_{k[t]_{(t)}}$ with the polynomial $g$ as in \eqref{eq:definition-mathcalY}.
        Let $Y_{12} \coloneq \{g_0 = 0\} \subset \CP^{N}_{k_0}$ be the $k_0$-variety containing the lines $L_1,L_2$, cf.\ \eqref{eq:definition-g0-g1}.
        Assume  the following conditions are satisfied.
        \begin{enumerate}[label=(\roman*)]
            \item $Y_\eta^\circ \coloneq \{x_0 \neq 0\} \subset Y_\eta$ is a smooth $k(t)$-variety; \label{item:thm:Nfold-genericsmooth}
            \item $[L_1 \cap Y_{12}^\circ] - [L_2 \cap Y_{12}^\circ] \neq 0 \in \CH_1(Y_{12}^\circ)/2$, where $Y_{12}^\circ \coloneq \{x_0 \neq 0\} \subset Y_{12}^{\text{sm}}$ is the open subscheme of the smooth locus $Y_{12}^{\text{sm}} \subset Y_{12}$. \label{item:thm:Nfold-conditionLines}
        \end{enumerate}
        Then for the $k[t]_{(t)}$-schemes $\mathcal{L}_1$, $\mathcal{L}_2 \subset \mathcal{Y}$ as in \eqref{eq:family-lines-L1-L2}, we have
        $$
            [\mathcal{L}_1 \cap Y^\circ_\eta] - [\mathcal{L}_2 \cap Y^\circ_\eta] \neq 0 \in \CH_1(Y^\circ_\eta)/2.
        $$
   \end{theorem}
   
   The proof of the theorem requires a brief analysis of the $k[t]_{(t)}$-scheme $\mathcal{Y}$, which we provide first.
    Consider the closed subscheme
    $$
        \mathcal{D} \coloneq \left\{x_0 \cdot (\lambda g_1(x_0,x_1,\dots,x_N,x_{N+1}+tx_0)+x_0^d) = 0\right\} \subset \mathcal{Y}
    $$
    with $g_1$ as in \eqref{eq:definition-g0-g1}. Let 
    \begin{equation}\label{eq:mathcalV-def}
        \mathcal{V} \coloneq \mathcal{Y} \setminus \left(\mathcal{D} \cup \mathrm{Sing}(Y_{12})\right),
    \end{equation}
    where $\mathrm{Sing}(Y_{12})$ is the singular locus of the closed subscheme $Y_{12} = Y_1 \cap Y_2 \subset \mathcal{Y}$. Recall that $Y_{12} = \{g_0 = 0\} \subset \CP^{N}$.
    We note that the generic fibre $V_\eta$ of $\mathcal{V}$ is smooth assuming \Cref{thm:Nfold-nontrivial-CH1} \labelcref{item:thm:Nfold-genericsmooth}. 
    The reduced special fibre consists of two irreducible components
    \begin{equation}\label{eq:mathcalV-irred-comp}
        \begin{aligned}
            V_1 &\coloneq \mathcal{V} \cap Y_1 = \{t = x_0^{1-d_0}g_0(x_0,x_1,\dots,x_N) + x_{N+1} = 0 \}\subset \mathcal{V}, \\
            V_2 &\coloneq \mathcal{V} \cap Y_2 = \{t = x_{N+1} = 0 \} \subset \mathcal{V},
        \end{aligned}
    \end{equation}
    which are both isomorphic to opens in $\mathbb{A}^{N}$. We denote their intersection by $V_{12} \coloneq V_1 \cap V_2$.

    \begin{lemma}\label{lem:singular-sextic-3fold-semistable-reduction}
        Let $\mathcal{V}$ be the $k[t]_{(t)}$-scheme as in \eqref{eq:mathcalV-def} and denote the irreducible components of its reduced special fibre by $V_1$ and $V_2$, see \eqref{eq:mathcalV-irred-comp}.
        Assume that $V_\eta$ is smooth over $k(t)$.
        Then the blow-up $\tilde{\mathcal{V}} \coloneq \blowup_{V_2} \mathcal{V}$ is a strictly semi-stable $k[t]_{(t)}$-scheme whose special fibre $\tilde{V}$ consists of three components $\tilde{V}_1,\tilde{V}_2,\tilde{V}_3$ such that $\tilde{V}_1 \cong V_1$, $\tilde{V}_2 \cong V_2$, $\tilde{V}_3$ is a $\CP^1$-bundle over $V_{12} = V_1 \cap V_2$, $\tilde{V}_1 \cap \tilde{V}_2 = \emptyset$, and $\tilde{V}_i \cap \tilde{V}_3$ is a section of $\tilde{V}_3 \to V_{12}$ for $i = 1,2$.
    \end{lemma}

    \begin{proof}
        The statement follows from the description of strictly semi-stable schemes given for instance in \cite[Proposition 1.3]{Hartl-semistable}. Indeed, the generic fibre of $\tilde{\mathcal{V}}$ is isomorphic to the generic fibre $V_\eta$ of $\mathcal{V}$; in particular it is smooth.
        Away from $V_{12}$ the scheme $\mathcal{V}$ is regular, so the blow-up is an isomorphism away from $V_{12}$.
        Étale locally at a point of $V_{12}$ the scheme $\mathcal{V}$ is given by
        \begin{equation}\label{eq:etale-loc-description-mathcalV}
            \Spec k[t]_{(t)}[u_1,u_2,\dots,u_{N+1}]/(t^2-u_1u_2).
        \end{equation}
        Blowing-up the irreducible component $V_2$ resolves the singularities, as the blow-up of \eqref{eq:etale-loc-description-mathcalV} along $\{t = u_2 = 0\}$ yields the two charts:
        $$
            \begin{aligned}
            &\Spec k[t]_{(t)}[u'_0,u_1,u_2,u_3,\dots,u_{N+1}]/(t-u'_0u_2,(u'_0)^2u_2 - u_1) \\
            &\Spec k[t]_{(t)}[u_0,u_1,u'_2,u_3,\dots,u_{N+1}]/(t-u_0,u_0 - u_1u'_2),
            \end{aligned}
        $$
        see also \cite[Proposition 2.2]{Hartl-semistable}. Thus, we find that $\tilde{\mathcal{V}}$ is strictly semi-stable by \cite[Proposition 1.3]{Hartl-semistable}.
        Its special fibre consists of three irreducible components $\tilde{V}_1 \cong V_1$, $\tilde{V}_2 \cong V_2$ and $\tilde{V}_3$, which is an étale locally trivial $\mathbb{P}^1$-fibration. The intersections $\tilde{V}_1 \cap \tilde{V}_3$ and $\tilde{V}_2 \cap \tilde{V}_3$ are sections of the étale locally trivial $\CP^1$-fibration $\Tilde{V}_3 \to V_{12}$, hence $\Tilde{V}_3 \to V_{12}$ is a (Zariski locally trivial) $\CP^1$-bundle.
    \end{proof}

    \begin{proof}[Proof of \Cref{thm:Nfold-nontrivial-CH1}]
        Let $\mathcal{V}$ be the $k[t]_{(t)}$-scheme as in \eqref{eq:mathcalV-def}. The generic fibre $V_\eta$ of $\mathcal{V}$ is an open subscheme of the $k(t)$-variety $Y^\circ_\eta$ in the statement of \Cref{thm:Nfold-nontrivial-CH1}.
        By the localization sequence, see \Cref{prop:localization-exact-seq}, it suffices to show that 
        \begin{equation}\label{eq:diff-lines-Veta}
            \gamma \coloneq [L_{1,\eta} \cap V_\eta] - [L_{2,\eta} \cap V_\eta] \neq 0 \in \CH_1(V_\eta)/2.
        \end{equation}
        Let $\tilde{\mathcal{V}}$ be the strictly semi-stable $k[t]_{(t)}$-scheme from \Cref{lem:singular-sextic-3fold-semistable-reduction}; note that we used here that $Y_\eta^\circ$ is smooth by \labelcref{item:thm:Nfold-genericsmooth}.
        Its generic fibre is isomorphic to $V_\eta$.
        Note that the assumptions of \Cref{lem:ref-spec-simplified} are satisfied for $\tilde{\mathcal{V}}$ by \Cref{lem:singular-sextic-3fold-semistable-reduction}. 
        Thus we get a simplified refined specialization map 
        \begin{equation}\label{eq:ref-spec-simplified-tildeV}
            \refspec \colon \CH_1(V_\eta)/2 \longrightarrow \CH_1(\tilde{V}_3)/2,
        \end{equation}
        see \eqref{eq:ref-specialization-simplified}.
        Since $\tilde{V}_3$ is a $\CP^1$-bundle over $V_{12}$, the projective bundle formula for Chow groups gives an isomorphism
        $$
            \CH_1(\tilde{V}_3) \cong \CH_0(V_{12}) \oplus \CH_1(V_{12}),
        $$
        see \cite[Theorem 3.3]{Fulton}.
        We note that $V_{12}$ is an open subscheme of $Y_{12} = \{g_0 = 0\} \subset \CP^N_{k}$ with $g_0 \in k_0[x_0,x_1,\dots,x_N]$ as in \eqref{eq:definition-g0-g1}. 
        More precisely,
        \begin{equation*}
            V_{12} = Y_{12} \setminus \left(D_\lambda \cup \mathrm{Sing}(Y_{12})\right),
        \end{equation*}
        where $D_\lambda \coloneq \{x_0 \cdot (\lambda g_1(x_0,x_1,\dots,x_N,x_{N+1}+tx_0)+x_0^d) = 0\} \subset Y_{12}$ with $g_1$ as in \eqref{eq:definition-g0-g1} and $\mathrm{Sing}(Y_{12}) \subset Y_{12}$ the singular locus.
        
        Then the description of the refined specialization map in \eqref{eq:ref-specialization-simplified} together with the definition of $\mathcal{L}_1$ and $\mathcal{L}_2$ in \eqref{eq:family-lines-L1-L2} yields that the composition of \eqref{eq:ref-spec-simplified-tildeV} with the projection onto the $\CH_1(V_{12})$ summand sends the cycle $\gamma$ from \eqref{eq:diff-lines-Veta} to
        $$
            \pr_{\CH_1(V_{12})} \refspec(\gamma) = [L_1 \cap V_{12}] - [L_2 \cap V_{12}] \in \CH_1(V_{12})/2,
        $$
        where $L_j \coloneq \{l_{j,i} = 0 : i \in I\} \subset \CP^N$ with $l_{j,i}$ as in \eqref{eq:definition-g0-g1} for $j = 1,2$.
        Thus it suffices to show that
        \begin{equation}\label{eq:L1-L2-reduction}
            [L_1] - [L_2] \notin \Ima \left(\CH_1(D_\lambda \cup \mathrm{Sing}(Y_{12}))/2 \longrightarrow \CH_1(Y_{12})/2\right).
        \end{equation}
        This follows directly from specializing $\lambda \to 0$.
        We provide the details for the convenience of the reader.
        Assume for contradiction that there exist one-cycles $\gamma_{\lambda} \in \CH_1(D_\lambda)/2$ and $\gamma_{\text{sing}} \in \CH_1(\mathrm{Sing}(Y_{12}))/2$ such that
        \begin{equation}\label{eq:L1-L2-in-Y12-before-spec}
            [L_1] - [L_2] = \gamma_{\lambda} + \gamma_{\text{sing}} \in \CH_1(Y_{12})/2,
        \end{equation}
        where we omit for simplicity the push-forward along closed embeddings.
        
        We consider the specialization of the equality \eqref{eq:L1-L2-in-Y12-before-spec} along $\lambda \to 0$.
        Since Fulton's specialization commutes with proper pushforward by \cite[Proposition 20.3]{Fulton}, it suffices to look at the specialization of the involved schemes.
        Note that $Y_{12}$, $L_1$, $L_2$, and $\mathrm{Sing}(Y_{12})$ are defined over $k_0$, hence they degenerate via $\lambda \to 0$ to the scheme defined by the same equations over $k_0$; for simplicity we denote them also by $Y_{12}$, $L_1$, $L_2$, and $\mathrm{Sing}(Y_{12})$, respectively.
        The closed subscheme $D_\lambda$ specializes via $\lambda \to 0$ to the non-reduced scheme 
        $$
            D_0 \coloneq \{x_0^{d+1} = 0\} \subset Y_{12}.
        $$
        In particular, the specialization of \eqref{eq:L1-L2-in-Y12-before-spec} via $\lambda \to 0$ reads
        \begin{equation*}
            [L_1] - [L_2] = \gamma_{0} + \gamma_{\text{sing}} \in \CH_1(Y_{12})/2,
        \end{equation*}
        for some $\gamma_{\text{sing}} \in \CH_1(\mathrm{Sing}(Y_{12}))/2$ and $\gamma_0 \in \CH_1(D_0)/2$,
        where we omit the proper pushforward along closed embeddings.
        This contradicts \labelcref{item:thm:Nfold-conditionLines} in the statement of the theorem.
        Thus \eqref{eq:L1-L2-reduction} holds as claimed, which finishes the proof.
    \end{proof}

    \subsection{Proof of main result}

    We aim to apply \Cref{thm:Nfold-nontrivial-CH1}
    such that the scheme $Y_{12}$ is the sextic threefold from \Cref{cor:sextic-CH1-open} and the polynomial $g_1 = 0$. 
    Recall that the lines $L_1$ and $L_2$ in \eqref{eq:singSextic-def-lines} are given by
    $$  
        L_1 = \{x_1 = x_2 = x_3 = 0\}, \quad L_2 = \{x_1 = x_2 = x_4 = 0\} \subset \CP^4_\C
    $$
    Then \Cref{thm:Nfold-nontrivial-CH1} yields the following.

    \begin{proposition}\label{prop:RCapplication-genericfibre}
        Let $g_0 \in \C[x_0,x_1,x_2,x_3,x_4]$ be a defining equation of the sextic hypersurface $X_0 \subset \CP^4$ as in \Cref{cor:sextic-CH1-open}.
        Then the affine septic hypersurface
        \begin{equation}\label{eq:RCapplication-genericfibre}
            Y^\circ \coloneq \{t^2 - (g_0(1,x_1,x_2,x_3,x_4) + x_5)x_{5} = 0\} \subset \aff^5_{\C(t)}
        \end{equation}
        is smooth, contains the affine lines
        \begin{equation}\label{eq:RCapplication-genericfibre-lines}
            \tilde{L}_1 = \{x_1 = x_2 = x_3 = x_5 + t = 0\}, \quad \tilde{L}_2 = \{x_1 = x_2 = x_4 = x_5 + t = 0\} \subset \aff^5_{\C(t)},
        \end{equation}
        and satisfies $[\Tilde{L}_1] - [\Tilde{L}_2] \neq 0 \in \CH_1(Y^\circ)/2$.
    \end{proposition}

    \begin{proof}
        We first show that $Y^\circ$ contains the lines \eqref{eq:RCapplication-genericfibre-lines} by essentially a similar argument as in \Cref{lem:family-singular-Nfold-observation-lines}. Indeed, we have that
        $$
            g_0 \in (x_1,x_2,x_3x_4) \subset \C[x_0,x_1,x_2,x_3,x_4]
        $$
        see \Cref{cor:sextic-CH1-open}. Thus, the polynomial 
        $g_0(1,x_1,x_2,x_3,x_4) \in \C[x_1,x_2,x_3,x_4]$ vanishes on both $\tilde{L}_1$ and $\tilde{L}_2$.
        Hence, the defining polynomial of $Y^\circ$ restricted to $\tilde{L}_1$ and $\tilde{L}_2$ reads
        $$
            t^2 - x_{5}^2 = (t + x_{5}) (t - x_{5}) = 0.
        $$
        We turn to checking the smoothness of $Y^\circ$ by the Jacobian criterion. The Jacobian reads
        $$
            \begin{pmatrix}
                -x_5 \partial_{x_1} g_0, -x_5 \partial_{x_2} g_0, -x_5 \partial_{x_3} g_0, -x_5 \partial_{x_4} g_0, -g_0 - 2x_5
            \end{pmatrix}
        $$
        Let $a = (a_1,a_2,a_3,a_4,a_5) \in \aff^5_{\overline{\C(t)}}$ be a geometric point of $Y^\circ$ and assume that $Y^\circ$ is singular at $a$.
        We note that the defining equation of $Y^\circ$ evaluated at $a$ simplifies using the vanishing of the last entry in the Jacobian to
        $$
            t^2 - (g_0(1,a_1,a_2,a_3,a_4) + a_5)a_{5} = t^2 + a_5^2;
        $$
        in particular, we find that $a_5 = \pm it \in \C(t)$ is non-zero. Thus, we find that the closed point $(a_1,a_2,a_3,a_4) \in \aff^4_{\overline{\C(t)}}$ is a singular point of the $\C(t)$-variety defined by
        $$
            g_0(1,a_1,a_2,a_3,a_4) + 2it \quad \text{or} \quad g_0(1,a_1,a_2,a_3,a_4) - 2 it.
        $$
        Both schemes are smooth by \Cref{lem:smoothness-variation-of-singular-sextic-3fold}; hence we find that $Y^\circ$ is smooth.
        
        It remains to show that $[\Tilde{L}_1] - [\Tilde{L}_2] \neq 0$ in $\CH_1(Y^\circ)/2$, which is a direct application of \Cref{thm:Nfold-nontrivial-CH1}.
        Indeed, let $k = \overline{\C(\lambda)}$ be an algebraic closure of a purely transcendental field extension of transcendence degree $1$. 
        Let $Y$ be the closure of $Y^\circ \times_{\C(t)} k(t) \subset \aff^5_{k(t)}$ in $\CP^5_{k(t)}$. Then we see that $Y$ is the septic hypersurface
        $$
            Y = \{t^2 x_0^7 - (g_0(x_0,x_1,x_2,x_3,x_4) + x_0^5x_5)x_{5} = 0\} \subset \CP^5_{k(t)}.
        $$
        We observe that $Y$ is the generic fibre of the family given by the polynomial
        $$
            t^2 x_0^7 - (g_0(x_0,\dots,x_4) + x_0^{5} x_{5})x_{5} \in k[t]_{(t)}[x_0,x_1,\dots,x_5],
        $$
        which is of the form \eqref{eq:definition-mathcalY}. 
        The condition \labelcref{item:thm:Nfold-genericsmooth} in \Cref{thm:Nfold-nontrivial-CH1} is satisfied, as $Y^\circ$ is smooth.
        Note that the $k_0$-variety $\{g_0 = 0\} \subset \CP^4_\C$ is the sextic threefold from \Cref{cor:sextic-CH1-open}, which implies that the assumption \labelcref{item:thm:Nfold-conditionLines} in \Cref{thm:Nfold-nontrivial-CH1} holds.
        Then \Cref{thm:Nfold-nontrivial-CH1} shows that $$
            [\tilde{L}_1 \times_{\C(t)} k(t)] - [\tilde{L}_2 \times_{\C(t)} k(t)] \neq 0 \in \CH_1(Y^\circ \times_{\C(t)} k(t))/2,
        $$
        which finishes the proof of the proposition.
    \end{proof}

    We briefly observe that the hypersurface $Y^\circ$ in \eqref{eq:RCapplication-genericfibre} gives rise to a singular hypersurface 
    $$
        \{t^2 - (g_0(1,x_1,x_2,x_3,x_4) + x_5)x_{5} = 0\} \subset \aff^6_{\C} = \Spec \C[x_1,x_2,x_3,x_4,x_5,t].
    $$
    Taking the closure in $\CP^4 \times \CP^2$ defines a (singular) hypersurface of bidegree $(6,2)$.
    By smoothing the hypersurface using a Lefschetz pencil, we obtain the following result, which implies \Cref{thm:intro-5fold}.

    \begin{theorem}\label{thm:Griff-RC5fold}
        For every $d \geq 6$, there exists a smooth complex hypersurface $X$ of bidegree $(d,2)$ in $\CP^4 \times \CP^2 = \operatorname{Proj} \C[x_0,x_1,x_2,x_3,x_4] \times \operatorname{Proj} \C[w_0,w_1,w_2]$ containing two subschemes
        \begin{equation}\label{eq:W1-W2-5fold}
            W_1 \coloneq \{x_1 = x_2 = x_3 = w_1 + w_2 = 0\}, \quad W_2 \coloneq \{x_1 = x_2 = x_4 = w_1 + w_2 = 0\}
        \end{equation}
        in $\CP^4 \times \CP^2$ such that $[W_1] - [W_2] \neq 0 \in \Griff^3(X)/2$.
    \end{theorem}

    \begin{proof}
        We divide the proof into two steps. In the first step we construct from $Y^\circ$ in \Cref{prop:RCapplication-genericfibre} a singular example $X_0$ containing $W_1,W_2$ as in \eqref{eq:W1-W2-5fold} such that $$
            [W_1] - [W_2] \neq 0 \in \CH_2(X_0)/2.
        $$
        The second step is to construct $X$ using a Lefschetz pencil and a degeneration argument.

        \textbf{Step 1.}
        Recall that the $\C(t)$-variety $Y^\circ$ in \eqref{eq:RCapplication-genericfibre} is given by the vanishing of the polynomial
        $$
            t^2 - (g_0(1,x_1,x_2,x_3,x_4) + x_{5})x_{5}
        $$
        in $\C(t)[x_1,x_2,x_3,x_4,x_5]$. 
        Consider the complex affine hypersurface 
        \begin{equation*}
            X_0^\circ \coloneq \{w_2^2 - (g_0(1,x_1,x_2,x_3,x_4) + w_1)w_1 = 0\} \subset \aff^6_{\C},
        \end{equation*}
        where $x_1,x_2,x_3,x_4,w_1,w_2$ are the affine coordinates.
        Note that $Y^\circ$ is the generic fibre of the natural morphism $X_0^\circ \to \aff^1_{w_2}$ given by the projection onto the $w_2$-coordinate.
        We immediately see that the affine subschemes
        $$
            W_1^\circ \coloneq \{x_1 = x_2 = x_3 = w_1 + w_2 = 0\}, \quad W_2^\circ \coloneq \{x_1 = x_2 = x_4 = w_1 + w_2 = 0\} \subset \aff^6_{\C}
        $$ 
        are contained in $X_0^\circ$ because $g_0 \in (x_1,x_2,x_3x_4) \subset \C[x_0,x_1,x_2,x_3,x_4]$ by \Cref{cor:sextic-CH1-open}.
        The localization exact sequence (\Cref{prop:localization-exact-seq}) induces a homomorphism
        $$
            \CH_2(X^\circ_0)/2 \longrightarrow \varinjlim\limits_{U \subset \aff^1} \CH_2\left(X_0^\circ \cap (\aff^5_\C \times U)\right)/2 \cong \CH_1(Y^\circ)/2,
        $$
        where the direct limit runs through all non-empty opens $U \subset \aff^1$.
        It follows from the construction that the cycle $[W_i^\circ] \in \CH_2(X_0^\circ)/2$ is sent to $[\tilde{L}_i] \in \CH_1(Y^\circ)/2$ for $i = 1,2$, where $\tilde{L}_i$ is as in \eqref{eq:RCapplication-genericfibre-lines}; hence \Cref{prop:RCapplication-genericfibre} shows that
        \begin{equation}\label{eq:RC5fold-reduction}
            [W_1^\circ] - [W_2^\circ] \neq 0 \in \CH_2(X_0^\circ)/2.
        \end{equation}
        Let $d \geq 6$ and consider the hypersurface
        $$
            X_0 \coloneq \{x_0^{d-6}\left(x_0^6w_2^2 - g_0(x_0,\dots,x_4)w_0w_1 - x_0^6w_1^2 \right) = 0\} \subset \CP^4_\C \times \CP^2_\C.
        $$
        We claim that $X_0$ contains the closed $W_1, W_2 \subset \CP^4 \times \CP^2$ as in \eqref{eq:W1-W2-5fold}.
        Indeed, the open dense subscheme $W_i^\circ$ of the complex variety $W_i$ is contained in $X_0^\circ$ for $i = 1,2$.
        Since $X_0^\circ \subset X_0$ is an open subscheme, the closed subscheme $X_0 \subset \CP^4_\C \times \CP^2_\C$ contains $W_i$, which is the closure of $W_i^\circ$ in $\CP^4_\C \times \CP^2_\C$.

        \textbf{Step 2.} Let $X_\infty \subset \CP^4_{\C} \times \CP^2_{\C}$ be a general hypersurface of bidegree $(d,2)$ containing $W_1$ and $W_2$.
        \Cref{prop:KA-Bertini-explicit-PnxPm} shows that $X_\infty$ is smooth.
        Indeed, $W_1$ and $W_2$ are two distinct two-dimensional smooth varieties contained in a smooth three-dimensional variety; hence, \eqref{eq:KA-inequality-check-2} is satisfied. 
        Note that the ideal sheaf of $W_1 \cup W_2$ twisted by $\mathcal{O}_{\CP^4 \times \CP^2}(2,1)$ is globally generated; hence $X_\infty$ is smooth as claimed.

        Consider the Lefschetz pencil given by $X_0$ and $X_\infty$.  Let $X$ be the geometric generic fibre of that Lefschetz pencil. We observe the following
        \begin{enumerate}[label=(\alph*)]
            \item $X$ contains $W_1$ and $W_2$ (base-changed to the algebraic closure of $\C(\CP^1)$), as $X_0$ and $X_\infty$ contain $W_1$ and $W_2$;
            \item $X$ is smooth, as it degenerates to the smooth variety $X_\infty$.
        \end{enumerate}
        The open subscheme $X^\circ \coloneq \{x_0w_0 \neq 0\} \subset X$ degenerates by construction to the open subscheme $X_0^\circ \subset X_0$.
        The induced specialization map \eqref{eq:Fulton-specialization} sends the cycle associated to $W_i \cap X^\circ \subset X$ to the cycle $[W_i^\circ] \in \CH_2(X_0^\circ)$; here we used \Cref{lem:specialization-basechange}.
        Thus, \eqref{eq:RC5fold-reduction} implies together with \Cref{prop:localization-exact-seq} that $[W_1] - [W_2] \neq 0 \in \CH_2(X)/2$.

        Since $\overline{\C(\CP^1)}$ and $\C$ are algebraically closed fields of the same transcendence degree over $\Q$, they are abstractly isomorphic. In particular, we can view the geometric generic fibre $X$ of the Lefschetz pencil as a smooth projective complex variety.
        We note that $X$ is a smooth complex hypersurface of bidegree $(d,2)$ in $\CP^4 \times \CP^2$. Thus, weak Lefschetz and Poinc\'are duality imply that $H^6(X,\Z) \cong \Z^3$.
        The cycle class map $\cycleclass \colon \CH_2(X) \to H^6(X,\Z)$ maps $[W_1] - [W_2]$ to $0$.
        Thus, the theorem follows from the fact that algebraically trivial cycles over algebraically closed fields are divisible, see \Cref{lem:comparison-CH-A}.
    \end{proof}

    \section{A fourfold over a non-closed field}\label{sec:RC4fold}

    We provide another application of \Cref{thm:Nfold-nontrivial-CH1}, which is the starting point for a construction of a fourfold over a non-closed field with non-trivial Chow group of one-cycles, which is rationally connected in characteristic $0$.
    Throughout, this section we fix an algebraically closed field $k_0$ of characteristic different from $2$ and the birational map
    \begin{equation}\label{eq:birationalmap-P4-P3P1-4foldsection}
        \Psi \colon \CP^4 \dashrightarrow \CP^3 \times \CP^1, \quad [x_0:x_1:x_2:x_3:x_4] \mapsto ([x_0:x_1:x_2:x_4],[x_0:x_3]).
    \end{equation}
    Note that $\Psi$ induces an isomorphism between the open subsets $\{x_0 \neq 0\} \subset \CP^4$ and $\{y_0z_0 \neq 0\} \subset \CP^3 \times \CP^1$ , where $y_0,y_1,y_2,y_3,z_0,z_1$ are the coordinates of $\CP^3 \times \CP^1$.
    Consider the induced homomorphism on graded rings
    \begin{equation}\label{eq:small-psi-4fold}
        \begin{aligned}
            \psi \colon k[y_0,y_1,y_2,y_3,z_0,z_1] &\longrightarrow k[x_0,x_1,x_2,x_3,x_4], \\
            h(y_0,y_1,y_2,y_3,z_0,z_1) &\longmapsto x_0^{\deg h}h\left(1,\frac{x_1}{x_0},\frac{x_2}{x_0},\frac{x_4}{x_0},1,\frac{x_3}{x_0}\right).
        \end{aligned}
    \end{equation}
    Then $\Psi$ induces a birational map between $\{f' = 0\} \subset \CP^3 \times \CP^1$ for $f' \in  k[y_0,y_1,y_2,y_3,z_0,z_1]$ and the hypersurface in $\{\psi(f') = 0\} \subset \CP^4$.

    \subsection{Special (non-normal) quartic surfaces}
    
    We start with the construction of a quartic surface given by a polynomial $g_0 \in k_0[x_0,x_1,x_2,x_3]$, which satisfies the assumption of \Cref{thm:Nfold-nontrivial-CH1} \labelcref{item:thm:Nfold-conditionLines}, 
    such that $\Psi$ induces a birational map to a $(2,3)$-hypersurface in $\CP^2 \times \CP^1$ viewed as the closed subscheme $\{y_3 = 0\} \subset \CP^3 \times \CP^1$.

    \begin{proposition}\label{prop:existence-quartic}
        Consider the three lines
        \begin{equation}\label{eq:choice-of-lines}
            L_1 = \{x_1 = x_3 = 0\}, \quad L_2 = \{x_1 = x_2 + x_3 = 0 \}, \quad L_3 = \{x_1 = x_0 + x_2 = 0 \} \subset \CP^3_{k_0}.
        \end{equation}
        Then there exists an irreducible quartic polynomial $g_0 \in k_0[x_0,x_1,x_2,x_3]$ satisfying the following conditions:
        \begin{enumerate}[label=(\roman*)]
            \item $\deg_{x_1,x_2} g_0 \leq 2$;\label{item:prop:existence-quartic:degree}
            \item $\deg_{x_3} g_0 \leq 3$;\label{item:prop:existence-quartic:degree_x3}
            \item \label{item:prop:existence-quartic:lines} the quartic surface $S_0 \coloneq \{g_0 = 0\} \subset \CP^3_{k_0}$ contains $L_2$ and $L_3$ in its smooth locus and the line $L_1 \subset S_0$ intersects the smooth locus.
        \end{enumerate}
        Moreover, we can assume that the closed subscheme $D_0 \coloneq \{x_0 = 0\} \subset S_0$ is of the form
        \begin{equation}\label{eq:quartic-surface-shape-of-D0}
            D_0 = \{x_0 = x_3^2 = 0\} \cup \{x_0 = q(x_1,x_2,x_3) = 0\} \subset \CP^3,
        \end{equation}
        where $q \in k_0[x_1,x_2,x_3]$ is an irreducible quadratic polynomial.
    \end{proposition}

    Before proving the proposition via a Bertini-type argument, see \Cref{prop:KA-Bertini}, we explain briefly the conditions in the proposition. The conditions \ref{item:prop:existence-quartic:degree} and \ref{item:prop:existence-quartic:degree_x3} ensure that $\Psi$ induces a birational map between the quartic surface $S_0 \coloneq \{g_0 = 0\} \subset \CP^3$ and a $(2,3)$-hypersurface in $\CP^2 \times \CP^1$.
    Condition \ref{item:prop:existence-quartic:lines} is used in the proof of \Cref{lem:condition2-maincriterion-for-surface} below.

    \begin{remark}\label{rem:K3-non-normal}
        The surface $S_0$ is necessarily non-normal. It contains the line $\{x_0 = x_3 = 0\}$ in its singular locus, because of the degree restriction for $x_1$ and $x_2$.
    \end{remark}

    \begin{proof}
        Let $L_0 \subset \CP^3$ be the closed subscheme corresponding to the homogeneous ideal $(x_0,x_3)^2 \subset k_0[x_0,x_1,x_2,x_3]$.
        Note that any quartic surface containing $L_0$ necessarily satisfies the degree condition \ref{item:prop:existence-quartic:degree}.

        We note that the plane $P \coloneq \{x_1 = 0\} \subset \CP^3$ does not contain $L_{0, \text{red}}$. 
        We observe that the line $L_1$ contains the point $[0:0:1:0] = (P \cap L_0)_{\text{red}}$, while $L_2$ and $L_3$ are disjoint from $L_0$.
        We aim to apply \Cref{prop:KA-Bertini} with $Z = \CP^3$ and $X = L_0 \cup L_1 \cup L_2 \cup L_3$ and $U = X \setminus L_0$ to show the proposition.

        Since $U \subset X$ is an open subset, the sheaf $\left.\Omega_X\right|_U$ is isomorphic to $\Omega^1_U$. Away from the three intersection points of the lines the scheme $U$ is smooth and the tangent space of $U$ at the intersection points is two-dimensional. Hence the inequality \eqref{eq:KA-inequality-check} is satisfied.

        Next, we compute the ideal sheaf of $X$. To this end, let $l = x_1 \in k_0[x_0,x_1,x_2,x_3]$ be a defining equation of $P$, and let $l_1 = x_3,\ l_2 = x_2 + x_3,\ l_3 = x_0 + x_2 \in k_0[x_0,x_1,x_2,x_3]$ be the linear polynomials. 
        We note that $L_i = V(l,l_i)$ for $i = 1,2,3$ and that $l_1 \in (x_0,x_3)$.
        Then, the ideal sheaf of $X$ is given by
        $$
            \mathcal{I}_X = (x_0,x_3)^2 \cap (l,l_1 l_2 l_3) = (lx_0^2,lx_0x_3,lx_3^2,x_0l_1 l_2 l_3,x_3l_1 l_2 l_3);
        $$
        Thus, we obtain a surjection $$
            \mathcal{O}_{\CP^3_{k_0}}(-3)^{\oplus 3} \oplus \mathcal{O}_{\CP^3_{k_0}}(-4)^{\oplus 2} \twoheadrightarrow \mathcal{I}_X.
        $$
        In particular, $\mathcal{I}_X(4)$ is globally generated. 
        Hence, we can apply \Cref{prop:KA-Bertini} to obtain a quartic polynomial $g_0$ satisfying \ref{item:prop:existence-quartic:degree} and \ref{item:prop:existence-quartic:lines}. 
        Since $l,l_3 \in k_0[x_0,x_1,x_2] \subset k_0[x_0,x_1,x_2,x_3]$, the condition \ref{item:prop:existence-quartic:degree_x3} is satisfied.
        The closed subscheme $D_0$ is of the form
        $$
            D_0 =\{x_0 = x_3^2 (a x_1m + b(x_2+x_3)(x_0+x_2)) = 0\} \subset \CP^3,
        $$
        where $m \in k_0[x_0,x_1,x_2,x_3]$ is a linear polynomial and $a,b \in k_0$. For a general choice of $m$, the polynomial $q \coloneq a x_1m(0,x_1,x_2,x_3) + bx_2(x_2+x_3)$ is irreducible, as $q$ contains the variable $x_3$ only linearly and $a x_1 + b x_2$ does not divide the polynomial.
    \end{proof}

    We end this subsection by proving that the quartic surface $S_0 = \{g_0 = 0\} \subset \CP^3$ with $g_0$ as in \Cref{prop:existence-quartic} satisfies the condition \labelcref{item:thm:Nfold-conditionLines} in \Cref{thm:Nfold-nontrivial-CH1}.

    \begin{lemma}\label{lem:condition2-maincriterion-for-surface}
        Let $S_0 \coloneq \{g_0 = 0\} \subset \CP^3_{k_0}$ be the quartic surface with $g_0$ as in \Cref{prop:existence-quartic}.
        Then the two lines $L_1$ and $L_2$ as in \eqref{eq:choice-of-lines} satisfy
        $$
            [L_1] - [L_2] \notin \Ima \left(\CH_1(D_0 \cup \mathrm{Sing}(S_0))/2 \longrightarrow \CH_1(S_0)/2\right), 
        $$
        where $D_0 \coloneq \{x_0 = 0\} \subset S_0$, $\operatorname{Sing} S_0$ is the singular locus of $S_0$, and the homomorphism is the pushforward along the natural closed embedding.
    \end{lemma}

    \begin{proof}
        Recall from \eqref{eq:quartic-surface-shape-of-D0} that the scheme $D_0$ consists of the two irreducible components (with reduced scheme structure), namely $L_0 = \{x_3 = 0\} \subset D_0$ with multiplicity $2$ and an integral conic $Q = \{q(x_1,x_2,x_3) = 0\} \subset D_0$. Hence, $[D_0] = 2[L_0] + [Q] \in \CH_1(D_0)$ and
        $$
            \CH_1(D_0) = \Z [L_0] \oplus \Z [Q] \cong  \Z [L_0] \oplus \Z [D_0].
        $$
        Note that $L_0$ is contained in the singular locus of $\{g_0 = 0\} \subset \CP^3_{k_0}$, see \Cref{rem:K3-non-normal}. Thus, it suffices to show that for any $a \in \Z$ and any class $\gamma \in \CH_1(S_0)$ supported on $\mathrm{Sing}(S_0)$ \begin{equation*}
            [L_1] - [L_2] - a [H] - \gamma \neq 0 \in \CH_1(S_0)/2, 
        \end{equation*}
        where $H \subset S_0$ is the hyperplane class.
        This follows from a straightforward computation of suitable intersection numbers.

        Let $\pi \colon \Tilde{S}_0 \to S_0$ be a resolution of $S_0$ (after normalization), which exists by \cite{Lipman}.
        Since $L_1$, $L_2$, and $L_3$ meet the smooth locus of $S_0$, their strict transforms are well-defined and we denote the strict transforms by $\Tilde{L}_1$, $\Tilde{L}_2$, and $\Tilde{L}_3$, respectively.
        Note that $H$ is a Cartier divisor; hence its pullback to $\Tilde{S}_0$ is well-defined and we denote it by $\Tilde{H}$.
        Let $a \in \Z$ be an integer and consider the one-cycle
        \begin{equation*}
            \Tilde{\gamma} \coloneq [\Tilde{L}_1] - [\Tilde{L}_2] - a [\Tilde{H}] \in \CH_1(\Tilde{S}_0)/2.
        \end{equation*}
        We aim to compute its intersection number with the one-cycle $[\Tilde{L}_2] - [\Tilde{L}_3]$ modulo $2$.
        Since $H$ is a Cartier divisor, the projection formula \cite[Proposition 2.3 (c)]{Fulton} implies that
        $$
            \deg(a [\Tilde{H}] \cdot_{\Tilde{S}_0}([\Tilde{L}_2] - [\Tilde{L}_3])) = \deg(a [H] \cdot_{S_0} ([L_2] - [L_3])) = a - a = 0.
        $$
        As $L_1$, $L_2$, and $L_3$ are contained in a plane, we get immediately that
        $$
            \deg\left(([\Tilde{L}_1]-[\Tilde{L}_2]) \cdot_{\tilde{S}_0} ([\Tilde{L}_2] - [\Tilde{L}_3])\right) = 1 - \deg(\Tilde{L}_2^2) \in \Z/2.
        $$
        Recall that $L_2$ is contained in the smooth locus of $S_0$. Hence, we find
        $$
            \deg(\Tilde{L}_2^2) = \deg(\mathcal{N}_{\tilde{L}_2/\tilde{S}_0}) = \deg(\mathcal{N}_{L_2/S_0}) = 2 - 4 = -2
        $$
        by considering the short exact sequence of normal bundles
        $$
            0 \longrightarrow \mathcal{N}_{L_2/S_0} \longrightarrow \underbrace{\mathcal{N}_{L_2/\CP^3}}_{= \mathcal{O}_{L_2}(1) \oplus \mathcal{O}_{L_2}(1)}\longrightarrow \underbrace{\left.\mathcal{N}_{S_0/\CP^3}\right|_{L_2}}_{= \mathcal{O}_{L_2}(4)} \longrightarrow 0,
        $$
        see for instance \cite[B7.4]{Fulton}. In total, the above computation shows that
        \begin{equation}\label{eq:L1-L2-degree-comp}
            \deg\left(\Tilde{\gamma} \cdot_{\tilde{S}_0} ([\Tilde{L}_2] - [\Tilde{L}_3])\right) = 1 \in \Z/2.
        \end{equation}

        On the other hand, assume for contradiction that there exists an integer $b \in \Z$ and a one-cycle $\gamma \in \CH_1(S_0)$ supported on the singular locus $S_{0, \ \text{sing}}$ of $S_0$ such that
        \begin{equation*}
            [L_1] - [L_2] = b [H] + \gamma \in \CH_1(S_0)/2.
        \end{equation*}
        Then Fulton's localization exact sequence (\Cref{prop:localization-exact-seq}) implies that the one-cycle
        $$
            [\Tilde{L}_1] - [\Tilde{L}_2] - b [\tilde{H}] \in \CH_1(\tilde{S_0})/2
        $$
        is supported on $E \coloneq \pi^{-1}(S_{0,\ \text{sing}})$.
        Since $L_2$ and $L_3$ do not intersect $S_{0, \ \text{sing}}$ by \Cref{prop:existence-quartic} \labelcref{item:prop:existence-quartic:lines}, we find that
        $$
            \deg\left(([\Tilde{L}_1] - [\Tilde{L}_2] - b [\tilde{H}])\cdot_{\tilde{S}_0} ([\Tilde{L}_2] - [\Tilde{L}_3])\right) = 0 \in \Z/2,
        $$
        which contradicts \eqref{eq:L1-L2-degree-comp} and thus completes the proof of the lemma.
    \end{proof}

     We construct a polynomial by a Bertini-type argument in order to apply \Cref{thm:Nfold-nontrivial-CH1}.

    \begin{lemma}\label{lem:existence-singular-sextic-3fold}
        A general polynomial $g'_1 \in (y_1,y_3,y_0 z_1 (y_2z_0 + y_0z_1)) \subset k_0[y_0,y_1,y_2,y_3,z_0,z_1]$ of bidegree $(3,3)$ defines a smooth hypersurface in $\CP^3 \times \CP^1$.
        Moreover, the sextic polynomial $g_1 \coloneq \psi(g'_1) \in k_0[x_0,x_1,x_2,x_3,x_4]$ is contained in the ideal $(x_1,x_4,x_3(x_2+x_3))$ and irreducible, where $\psi$ is the homomorphism defined in \eqref{eq:small-psi-4fold}.
    \end{lemma}

    \begin{proof} 
        The lemma follows from a direct application of \Cref{prop:KA-Bertini-explicit-PnxPm}.
        Indeed, we check the two conditions of \Cref{prop:KA-Bertini-explicit-PnxPm}.
        Note that the ideal $(y_1,y_3,y_0 z_1 (y_2z_0 + y_0z_1))$ defines a union of three distinct smooth one-dimensional varieties contained in a smooth two-dimensional variety; hence the condition \eqref{eq:KA-inequality-check-2} is satisfied. 
        Moreover, we immediately see that the ideal sheaf $\mathcal{I}$ admits a surjection
        $$
            \mathcal{O}(-1,0) \oplus \mathcal{O}(-1,0) \oplus \mathcal{O}(-2,-2) \twoheadrightarrow \mathcal{I}.
        $$
        In particular, $\mathcal{I}(2,2)$ is globally generated. Hence, \Cref{prop:KA-Bertini-explicit-PnxPm} implies that a general element $g'_1 \in H^0(\CP^3 \times \CP^1,\mathcal{I}(3,3))$ defines a smooth hypersurface of bidegree $(3,3)$.

        Then $g_1 \coloneq \psi(g'_1)$ defines a sextic hypersurface $Z$ in $\CP^4$, which is clearly contained in the ideal $(x_1,x_4,x_3(x_2+x_3))$.
        It remains to show that the polynomial $g_1$ is irreducible. Since $g'_1$ is irreducible by construction, it suffices to show that $g_1$ is not divisible by $x_0$.
        This holds for a general choice of $g'_1$.
    \end{proof}
    
    Recall that $k_0$ is an algebraically closed field of characteristic different from $2$. The following proposition is an application of \Cref{thm:Nfold-nontrivial-CH1}.

    \begin{proposition}\label{prop:33hypers-Ch1}
        Let $k$ be the algebraic closure of a field extension $k_0(\lambda)/k_0$ with $\lambda$ transcendental over $k_0$.
        Let $g_0 \in k_0[x_0,x_1,x_2,x_3]$ and $g_1 \in k_0[x_0,x_1,x_2,x_3,x_4]$ be polynomials as in \Cref{prop:existence-quartic} and in \Cref{lem:existence-singular-sextic-3fold}, respectively.
        Then the $k(t)$-variety
        \begin{equation}\label{eq:prop:33hypers-Ch1-definitionZ}
            Z \coloneq \{t^2 (\lambda g_1(x_0,x_1,x_2,x_3,x_4 + t x_0) + x_0^6) - (g_0(x_0,x_1,x_2,x_3) + x_0^3 x_4)x_0x_4 = 0\}
        \end{equation}
        in $\CP^{4}_{k(t)}$ is birational via the map $\Psi$ in \eqref{eq:birationalmap-P4-P3P1-4foldsection} to a smooth $(3,3)$-hypersurface in $\CP^3_{k(t)} \times \CP^1_{k(t)}$.
        The open subscheme $Z^\circ \coloneq \{x_0 \neq 0\} \subset Z$ satisfies:
        \begin{equation}\label{eq:prop:33hypers-Ch1-non-trivial}
            [\Lambda_+ \cap Z^\circ] - [\Lambda_- \cap Z^\circ] \neq 0 \in \CH_1(Z^\circ)/2,
        \end{equation}
        where $\Lambda_+ \coloneq \{x_1 = x_3 = x_4 + tx_0 = 0\}, \ \Lambda_- \coloneq \{x_1 = x_2 + x_3 = x_4 + tx_0 = 0\} \subset \CP^4_{k(t)}$.
    \end{proposition}

    \begin{proof}
        We note that the defining polynomial of $Z$ in \eqref{eq:prop:33hypers-Ch1-definitionZ} has combined degree at most $3$ in the variables $x_1,x_2,x_4$ and degree at most $3$ in the variables $x_3$ by \Cref{prop:existence-quartic} \ref{item:prop:existence-quartic:degree} and \ref{item:prop:existence-quartic:degree_x3} and the construction of $g_1$ in \Cref{lem:existence-singular-sextic-3fold}. 
        In particular the map $\Psi$ sends $Z$ to a $(3,3)$-hypersurface $Z'$ in $\CP^3_{k(t)} \times \CP^1_{k(t)}$.
        The scheme $Z'$ degenerates via $\lambda^{-1} \to 0$ to a $(3,3)$-hypersurface in $\CP^3_{k_0(t)} \times \CP^1_{k_0(t)}$, which is smooth by \Cref{lem:existence-singular-sextic-3fold}. 
        Hence $Z'$ is smooth, as it is proper over $k(t)$, see for instance \cite[Remark 2.6]{L-Skauli}.

        We aim to apply \Cref{thm:Nfold-nontrivial-CH1}. Note that $Z$ is the generic fibre of the $k[t]_{(t)}$-scheme given by the polynomial
        $$
            t^2 (\lambda g_1(x_0,x_1,x_2,x_3,x_4 + t x_0) + x_0^6) - (g_0(x_0,x_1,x_2,x_3) + x_0^3 x_4)x_0x_4 \in k[t]_{(t)}[x_0,x_1,x_2,x_3,x_4],
        $$
        which is of the form \eqref{eq:definition-mathcalY}. 
        The $k(t)$-variety $Z^\circ$ is smooth, as it is isomorphic to an open of the smooth variety $Z'$; thus condition \labelcref{item:thm:Nfold-genericsmooth} of \Cref{thm:Nfold-nontrivial-CH1} is satisfied. 
        The condition \labelcref{item:thm:Nfold-conditionLines} is satisfied by \Cref{lem:condition2-maincriterion-for-surface}; here we used the localization exact sequence, see \Cref{prop:localization-exact-seq}.
        Thus we can apply \Cref{thm:Nfold-nontrivial-CH1}, which shows \eqref{eq:prop:33hypers-Ch1-non-trivial}. 
    \end{proof}

    \subsection{The double cover construction}

    We construct a double cover of $\CP^3 \times \CP^1$ branched along a smooth $(6,6)$-divisor with a non-trivial one-cycle. To this end, we consider a family of the form
    \begin{equation}\label{eq:double-cover-deg-idea}
        \mathcal{X} \coloneq \{s^2 f + w^2 - g^2 = 0\} \subset \CP_{k(t,\nu)[s]_{(s)}}(1^5,6),
    \end{equation}
    where $\nu$ is a transcendental element over $k(t)$, $f \in k(t,\nu)[s]_{(s)}[x_0,x_1,x_2,x_3,x_4]$ is a polynomial of degree $12$, and $g \in k(t)[x_0,x_1,x_2,x_3,x_4]$ is a defining equation of the scheme $Z$ as in \Cref{prop:33hypers-Ch1}.
    Recall that $Z$ is birational via the map \eqref{eq:birationalmap-P4-P3P1-4foldsection} to a smooth $(3,3)$-hypersurface in $\CP^3 \times \CP^1$.
    To obtain a rationally connected fourfold with a non-trivial one-cycle, we will choose the polynomial $f$ such that the generic fibre is birational via the map \eqref{eq:birationalmap-P4-P3P1-4foldsection} to a double cover of $\CP^3 \times \CP^1$ branched along a smooth $(6,6)$-divisor and such that the non-trivial class from \Cref{prop:33hypers-Ch1} lifts to the generic fibre.
    Then we use similar arguments as in \Cref{thm:Nfold-nontrivial-CH1} to show that this class is also non-zero.

    Recall that $k_0$ is an algebraically closed field with $\charac k_0 \neq 2$ and $k$ is an algebraic closure of a field extension $k_0(\lambda)/k_0$ with $\lambda$ transcendental over $k_0$.
    Let $k(t) = \Frac k[t]_{(t)}$ be a purely transcendental field extension of $k$.
    Consider the $k(t)[s]_{(s)}$-schemes \begin{equation}\label{eq:choice-of-lines-step2}
    \begin{aligned}
        \mathcal{L}_+ &\coloneq \{x_1 = x_3 + s(x_2+x_3) = x_4 + tx_0 = 0\} \subset \CP^4_{k(t)[s]_{(s)}}, \\
        \mathcal{L}_- &\coloneq \{x_1 = x_2+x_3 = x_4 + tx_0 = 0\} \subset \CP^4_{k(t)[s]_{(s)}}.
    \end{aligned}
    \end{equation}
    We note that the special fibre of $\mathcal{L}_+$ and $\mathcal{L}_-$ is exactly $\Lambda_+$ and $\Lambda_-$ from \Cref{prop:33hypers-Ch1}, respectively. 
    The birational map $\Psi$ from \eqref{eq:birationalmap-P4-P3P1-4foldsection} maps $\mathcal{L}_+$ and $\mathcal{L}_-$ birationally to the subschemes
    $$
        \begin{aligned}
            \mathcal{L}'_+ &\coloneq \{y_1 = y_0z_1 + s(y_2z_0 + y_0z_1) = y_3 + t y_0 = 0\} \subset \CP^3_{k(t)[s]_{(s)}} \times \CP^1_{k(t)[s]_{(s)}}, \\
            \mathcal{L}'_- &\coloneq \{y_1 = y_2z_0 + y_0z_1  = y_3 + t y_0 = 0\} \subset \CP^3_{k(t)[s]_{(s)}} \times \CP^1_{k(t)[s]_{(s)}}.
        \end{aligned}
    $$
    A Bertini-type argument shows the following lemma.
    
    \begin{lemma}\label{lem:existence-66-hypersurf}
        A general polynomial $f'_1$ of bidegree $(6,6)$ in the ideal
        \begin{equation}\label{eq:66hypers-ideal}
            \left(y_1,y_3+ty_0,(y_2z_0 + y_0z_1)(y_0z_1 + s(y_2z_0 + y_0z_1))\right) \subset k(t,s)[y_0,y_1,y_2,y_3,z_0,z_1]
        \end{equation}
        is irreducible, defines a smooth hypersurface in $\CP^3_{k(t,s)} \times \CP^1_{k(t,s)}$, and the polynomial \begin{equation}\label{eq:def-f1}
            f_1 \coloneq \psi(f'_1) \in \left(x_1,x_4 + tx_0,(x_2+x_3)(x_3 + s(x_2+x_3))\right) \subset k(t,s)[x_0,x_1,x_2,x_3,x_4]
        \end{equation}    
        is irreducible, where $\psi$ is as in \eqref{eq:small-psi-4fold}.
    \end{lemma}

    \begin{proof}
        We aim to apply \Cref{prop:KA-Bertini-explicit-PnxPm}. Since the ideal \eqref{eq:66hypers-ideal} defines a union of two irreducible $1$-dimensional schemes contained in a smooth $2$-dimensional variety, it follows that the inequality \eqref{eq:KA-inequality-check-2} is satisfied.
        We note that the ideal sheaf $\mathcal{I}$ associated to the ideal  \eqref{eq:66hypers-ideal} admits a surjection
        $$
            \mathcal{O}_{\CP^3 \times \CP^1}(-1,0)^{\oplus 2} \oplus \mathcal{O}_{\CP^3 \times \CP^1}(-2,-2) \twoheadrightarrow \mathcal{I}.
        $$
        Thus \Cref{prop:KA-Bertini-explicit-PnxPm} shows that a general polynomial $f'_1$ in the ideal \eqref{eq:66hypers-ideal} defines a smooth hypersurface in $\CP^3_{k(t,s)} \times \CP^1_{k(t,s)}$; in particular such general $f'_1$ is irreducible.
        
        Note that $f_1 \coloneq \psi(f'_1)$ satisfies \eqref{eq:def-f1} by the construction of \eqref{eq:small-psi-4fold}. Since $f'_1$ is irreducible, we find that $f_1$ is irreducible if and only if $x_0$ does not divide $f_1$, see also the proof of \Cref{lem:existence-singular-sextic-3fold}. 
        This clearly holds for a general choice of $f'_1$.
    \end{proof}

    We turn to the construction of the family as indicated in \eqref{eq:double-cover-deg-idea}.
    Let $k(t,\nu)$ be a field extension of $k(t)$, given by adjoining a transcendental element $\nu$ over $k(t)$.
    We denote the polynomial defining the hypersurface $Z$ in \eqref{eq:prop:33hypers-Ch1-definitionZ} by $g \in k(t)[x_0,x_1,x_2,x_3,x_4]$, i.e.\
    \begin{equation}\label{eq:definition-g}
        g \coloneq t^2 (\lambda g_1(x_0,x_1,x_2,x_3,x_4 + t x_0) + x_0^6) - (g_0(x_0,x_1,x_2,x_3) + x_0^3 x_4)x_0x_4,
    \end{equation} 
    where $g_0 \in k_0[x_0,x_1,x_2,x_3]$ is as in \Cref{prop:existence-quartic} and $g_1 \in k_0[x_0,x_1,x_2,x_3,x_4]$ is as in \Cref{lem:existence-singular-sextic-3fold}.
    Then consider the $k(t,\nu)[s]_{(s)}$-scheme
    \begin{equation}\label{eq:key-family-deg-of-double-cover}
        \mathcal{X} \coloneq \left\{s^2(\nu^{-1}f_1 + 2\nu x_0^6 f_2 + \nu^2 x_0^{12})+ g^2 - w^2= 0 \right\} \subset \CP_{k(t,\nu)[s]_{(s)}}(1^5,6),
    \end{equation}
    where $w$ denotes the coordinate of weight $6$ in $\CP(1^5,6)$,
    $f_1 \in k(t)[s]_{(s)}[x_0,x_1,x_2,x_3,x_4]$ is a polynomial as in \Cref{lem:existence-66-hypersurf},
    and $f_2$ is given by
    \begin{equation}\label{eq:def-f2}
        f_2 \coloneq \frac{x_2+x_3}{x_3} g(x_0,0,x_2,x_3,-tx_0) \in k(t)[x_0,x_2,x_3].
    \end{equation}
    We observe that $f_2$ is indeed a polynomial. 

    \begin{lemma}\label{lem:properties-f2}
        Let $g \in k(t)[x_0,x_1,x_2,x_3,x_4]$ be the polynomial as in \eqref{eq:definition-g}. Then
        $$
            g(x_0,0,x_2,x_3,-tx_0) \in k(t)[x_0,x_2,x_3]
        $$
        is contained in the ideal $(x_3)$ and its degree as a polynomial in $x_i$ is at most $i$ for $i = 2,3$.
    \end{lemma}

    \begin{proof}
        We note that $g_0 \in (x_1,x_3) \subset k_0[x_0,x_1,x_2,x_3]$ by \Cref{prop:existence-quartic} \labelcref{item:prop:existence-quartic:lines} and that $g_1 \in (x_1,x_4,x_3) \subset k_0[x_0,x_1,x_2,x_3,x_4]$ by \Cref{lem:existence-singular-sextic-3fold}. Thus the polynomial
        $$
            g(x_0,0,x_2,x_3,-tx_0) = t^2 \lambda g_1(x_0,0,x_2,x_3,0) + tg_0(x_0,0,x_2,x_3)x_0^2 \in k(t)[x_0,x_2,x_3],
        $$
        is contained in the ideal $(x_3)$ as claimed. 
        Note that $\deg_{x_2} g_0 \leq 2$ and $\deg_{x_3} g_0 \leq 3$ by
        \Cref{prop:existence-quartic} \labelcref{item:prop:existence-quartic:degree,item:prop:existence-quartic:degree_x3}. The same statement also holds for the polynomial $g_1(x_0,0,x_2,x_3,0) \in k_0[x_0,x_2,x_3]$ by \Cref{lem:existence-singular-sextic-3fold}; here we used that $g'_1 \in (y_1,y_3,y_0z_1)$.
    \end{proof}

    \subsection{Analysis of the family}
    We keep the notation as in the previous subsection. After a brief analysis of the family \eqref{eq:key-family-deg-of-double-cover}, we prove \Cref{prop:intro-4fold-nonclosed}.

    \begin{lemma}\label{lem:double-cover-generic-fibre-smooth}
        Let $X_\eta$ be the generic fibre of the $k(t,\nu)[s]_{(s)}$-scheme $\mathcal{X}$ as in \eqref{eq:key-family-deg-of-double-cover}. Then the map $\Psi$ from \eqref{eq:birationalmap-P4-P3P1-4foldsection} induces a birational map from $X_\eta$ to a double cover $X'$ of $\CP^3 \times \CP^1$ branched over a smooth $(6,6)$-divisor.
    \end{lemma}

    \begin{proof}
        It suffices to show that the map $\Psi$ maps the branch divisor
        \begin{equation*}
            B_\eta \coloneq \{s^2 (\nu^{-1}f_1 + 2 \nu x_0^6 f_2 + \nu^2 x_0^{12}) + g^2 = 0 \} \subset \CP^4_{k(t,\nu,s)}
        \end{equation*}
        birationally to a smooth hypersurface in $\CP^3 \times \CP^1$ of bidegree $(6,6)$.      
        Consider the map $\psi \colon k[y_0,y_1,y_2,y_3,z_0,z_1] \to k[x_0,x_1,x_2,x_3,x_4]$ from \eqref{eq:small-psi-4fold}. Then the following holds:
        \begin{itemize}
            \item $f_1 = \psi(f'_1)$ for some bihomogeneous polynomial $f'_1 \in k(t)[s]_{(s)}[y_0,y_1,y_2,y_3,z_0,z_1]$ of bidegree $(6,6)$, see \Cref{lem:existence-66-hypersurf};
            \item $g = \psi(g')$ for some bihomogeneous polynomial $g' \in k(t)[y_0,y_1,y_2,y_3,z_0,z_1]$ of bidegree $(3,3)$ by \Cref{prop:33hypers-Ch1};
            \item $\deg f_2 \leq 6$, cf.\ \eqref{eq:def-f2}. 
        \end{itemize}
        Thus $\Psi$ maps $B_\eta$ birationally to a $(6,6)$-hypersurface in $\CP^3 \times \CP^1$, which we denote by $B'_{\eta}$.
        We show that $B'_{\eta}$ is smooth by specializing $\nu \to 0$. 
        The branch divisor $B_\eta$ degenerates via $\nu \to 0$ to the hypersurface $\{f_1 = 0\} \subset \CP^4_{k(t,s)}$, which is mapped via $\Psi$ birationally to a smooth $(6,6)$-hypersurface in $\CP^3_{k(t,s)} \times \CP^1_{k(t,s)}$, see \Cref{lem:existence-66-hypersurf}.
        As the map $\Psi$ commutes with the specialization and $B'_{\eta}$ is proper over $k(t,s)$, we conclude that $B'_{\eta}$ is smooth.
    \end{proof}

    \begin{lemma}\label{lem:double-cover-lines}
        The $k(t,\nu)[s]_{(s)}$-scheme $\mathcal{X}$ as in \eqref{eq:key-family-deg-of-double-cover} contains
        \begin{equation}\label{eq:def-tildeL+-}
            \begin{aligned}
                \tilde{\mathcal{L}}_+ &\coloneq \{x_1 = x_3 + s(x_2+x_3) = x_4 + tx_0 = w - s(\nu x_0^6 + f_2) = 0\} \subset \CP(1^5,6), \\
                \tilde{\mathcal{L}}_- &\coloneq \{x_1 = x_2+x_3 = x_4 + tx_0 = w - s\nu x_0^6 = 0\} \subset \CP(1^5,6).
            \end{aligned}
        \end{equation}
        as closed subschemes, where $f_2 \in k(t)[x_0,x_2,x_3]$ is as in \eqref{eq:def-f2}.
    \end{lemma}

    \begin{proof}
        We start with the following observations.
        \begin{itemize}
            \item $f_1$ vanishes both on $\mathcal{L}_+$ and $\mathcal{L}_-$ as in \eqref{eq:choice-of-lines-step2} by \Cref{lem:existence-66-hypersurf};
            \item $f_2$ vanishes on $\tilde{\mathcal{L}}_-$, as $f_2 \in (x_2+ x_3) \subset k(t)[s]_{(s)}[x_0,x_1,x_2,x_3,x_4]$;
            \item the polynomial $g$ vanishes on $\tilde{\mathcal{L}}_-$ by \Cref{lem:family-singular-Nfold-observation-lines};
            \item the restriction of the polynomial $g$ to the scheme $\tilde{\mathcal{L}}_+$ agrees with $-s f_2$ by \eqref{eq:def-f2}.
        \end{itemize}
        Hence, the restrictions of the defining equation of $\mathcal{X}$ in \eqref{eq:key-family-deg-of-double-cover} to $\tilde{\mathcal{L}}_-$ and to $\tilde{\mathcal{L}}_+$ read
        $$
            \begin{aligned}
                & s^2 \nu^2 x_0^{12} - w^2 = (s \nu x_0^6 - w)(s \nu x_0^6 + w) = 0 \quad \text{and} \\
                & s^2 (2\nu f_2 x_0^6 + \nu^2 x_0^{12} + f_2^2) - w^2 = s^2(f_2 + \nu x_0^6)^2 - w^2 = 0,
            \end{aligned}
        $$
        respectively. This concludes the proof of the lemma.
    \end{proof}
    
    Consider the open subscheme 
    \begin{equation}\label{eq:mathcalU}
        \mathcal{U} \coloneq \{x_0(\nu^{-1}f_1 + 2\nu x_0^6 f_2 + \nu^2 x_0^{12}) \neq 0\} \subset \mathcal{X}
    \end{equation}
    of the $k(t,\nu)[s]_{(s)}$-scheme $\mathcal{X}$ as in \eqref{eq:key-family-deg-of-double-cover}.
    Its generic fibre $U_\eta$ is smooth by \Cref{lem:double-cover-generic-fibre-smooth}. The reduced special fibre of $\mathcal{U}$ consists of the two irreducible components
    \begin{equation}\label{eq:mathcalU-irreducibleComp}
            U_1 \coloneq \{s = g - w = 0\} \subset \mathcal{U} \qquad \text{and} \qquad
            U_2 \coloneq \{s = g + w = 0\} \subset \mathcal{U},
    \end{equation}
    which are both isomorphic to an open subscheme of $\aff^4$. Their intersection $U_{12} \coloneq U_1 \cap U_2$ is an open subscheme of $Z \times_{k(t)} k(t,\nu)$, where $Z$ is as in \Cref{prop:33hypers-Ch1}. Thus an argument similar to the proof of \Cref{lem:singular-sextic-3fold-semistable-reduction} shows the following.

    \begin{lemma}\label{lem:fourfold-semistable-reduction}
        Let $\mathcal{U}$ be the $k(t,\nu)[s]_{(s)}$-scheme as in \eqref{eq:mathcalU} and denote its irreducible components of the reduced special fibre by $U_1$ and $U_2$, see \eqref{eq:mathcalU-irreducibleComp}. Then $\tilde{U} \coloneq \blowup_{U_2} \mathcal{U}$ is a strictly semi-stable $k(t,\nu)[s]_{(s)}$-scheme whose special fibre $\Tilde{U}$ consists of three components $\Tilde{U}_1$, $\Tilde{U}_2$, and $\Tilde{U}_3$ such that $\Tilde{U}_1 \cong U_1$, $\Tilde{U}_2 \cong U_2$, $\Tilde{U}_3$ is a $\CP^1$-bundle over $U_{12} = U_1 \cap U_2$, $\Tilde{U}_1 \cap \Tilde{U}_2 = \emptyset$, and $\Tilde{U}_i \cap \Tilde{U}_3$ is a section of $\Tilde{U}_3 \to U_{12}$ for $i = 1,2$.
    \end{lemma}
    
    \begin{proof}
        The generic fibre of $\tilde{\mathcal{U}}$ is smooth, as it is isomorphic to the generic fibre $U_\eta$ of $\mathcal{U}$.
        Away from $U_{12}$ the scheme $\mathcal{U}$ is regular, so the blow-up is an isomorphism away from $U_{12}$.
        Étale locally at a point of $U_{12}$ the scheme $\mathcal{U}$ is given by
        \begin{equation}\label{eq:etale-loc-description-mathcalU}
            \Spec k(t,\nu)[s]_{(s)}[u_1,u_2,u_3,u_4,u_5]/(s^2-u_1u_2).
        \end{equation}
        Blowing-up the irreducible component $U_2$ resolves the singularities, as the blow-up of \eqref{eq:etale-loc-description-mathcalU} along $\{s = u_2 = 0\}$ yields the two charts:
        $$
            \begin{aligned}
            &\Spec k(t,\nu)[s]_{(s)}[u'_0,u_1,u_2,u_3,u_4,u_5]/(s-u'_0u_2,(u'_0)^2u_2 - u_1) \\
            &\Spec k(t,\nu)[s]_{(s)}[u_0,u_1,u'_2,u_3,u_4,u_5]/(s-u_0,u_0 - u_1u'_2),
            \end{aligned}
        $$
        see also \cite[Proposition 2.2]{Hartl-semistable}. 
        Thus, we find that $\tilde{\mathcal{U}}$ is strictly semi-stable by \cite[Proposition 1.3]{Hartl-semistable}.
        Its special fibre consists of three irreducible components $\tilde{U}_1 \cong U_1$, $\tilde{U}_2 \cong U_2$ and $\tilde{U}_3$, which is an étale locally trivial $\mathbb{P}^1$-fibration over $U_{12}$.
        The intersections $\tilde{U}_1 \cap \tilde{U}_3$ and $\tilde{U}_2 \cap \tilde{U}_3$ are sections of the étale locally trivial $\CP^1$-fibration $\Tilde{U}_3 \to U_{12}$, hence it is a (Zariski locally trivial) $\CP^1$-bundle.
    \end{proof}
    The main result of this section is the following theorem.

    \begin{theorem}\label{prop:doublecover-nonzero-CH1}
        Let $U_\eta$ be the generic fibre of the $k(t,\nu)[s]_{(s)}$-scheme $\mathcal{U}$ as in \eqref{eq:mathcalU} and let $\tilde{\mathcal{L}}_+, \tilde{\mathcal{L}}_- \subset \mathcal{X}$ be the $k(t,\nu)[s]_{(s)}$-schemes as in \eqref{eq:def-tildeL+-}. Then we have
        $$
            [\tilde{\mathcal{L}}_+ \cap U_\eta] - [\tilde{\mathcal{L}}_- \cap U_\eta] \neq 0 \in \CH_1(U_\eta)/2.
        $$
        In particular, the double cover $X'$ of $\CP^3 \times \CP^1$ branched along a smooth $(6,6)$-divisor, as in \Cref{lem:double-cover-generic-fibre-smooth}, contains a one-cycle $\alpha \in \CH_1(X')$ such that $\alpha \neq 0 \in \CH_1(X')/2$. 
        If $k(t,\nu,s) \subset \C$, then the base-change $\alpha_\C$ is homologically trivial.
    \end{theorem}

    \begin{remark}
        We note that $X'$ is defined over the subfield $k_0(\lambda,t,\nu,s) \subset k(t,\nu,s)$.
    \end{remark}

    \begin{proof}
        Let $\Tilde{U}$ be the strictly semi-stable $k(t,\nu)[s]_{(s)}$-scheme from \Cref{lem:fourfold-semistable-reduction}. Since  $\Tilde{U}$ satisfies the assumption of \Cref{lem:ref-spec-simplified}, we get a homomorphism
        \begin{equation*}
            \refspec \colon \CH_1(U_\eta)/2 \longrightarrow \CH_0(U_{12})/2 \oplus \CH_1(U_{12})/2,
        \end{equation*}
        where we used the projective bundle formula for Chow groups, cf.\ \cite[Theorem 3.3]{Fulton}. Recall that $U_{12}$ is an open subscheme of $Z \times_{k(t)} k(t,\nu)$ with $Z$ as in \Cref{prop:33hypers-Ch1}. 
        The descriptions of the map $\refspec$ in \Cref{lem:ref-spec-simplified} and of the subschemes $\Tilde{L}_{\pm}$ in \eqref{eq:def-tildeL+-} yield that
        $$
                \pr_{\CH_1(U_{12})} \refspec([\Tilde{L}_{\pm} \cap U_\eta]) = [(\Lambda_{\pm} \times_{k(t)} k(t,\nu)) \cap U_{12}] \in \CH_1(U_{12})/2,
        $$
        where $\Lambda_{\pm}$ are as in \Cref{prop:33hypers-Ch1}. Thus it suffices to show
        $$
            \gamma \coloneq \left[(\Lambda_+ \times_{k(t)} k(t,\nu)) \cap U_{12}\right] - \left[(\Lambda_- \times_{k(t)} k(t,\nu)) \cap U_{12}\right] \neq 0 \in \CH_1(U_{12})/2.
        $$
        We consider the specialization of $\gamma$ via $\nu^{-1} \to 0$: Recall that $$
            U_{12} = \{x_0(\nu^{-3}\left.f_1\right|_{s=0} + 2\nu^{-1} x_0^6 f_2 + x_0^{12}) \neq 0\} \subset Z \times_{k(t)} k(t,\nu^{-1}),
        $$
        in particular $U_{12}$ degenerates to $Z^\circ = \{x_0 \neq 0\} \subset Z$.
        Since $\Lambda_+$ and $\Lambda_-$ are defined over $k(t)$, it follows that the specialization of $\gamma$ is given by
        $$
             [\Lambda_+ \cap Z^\circ] - [\Lambda_- \cap Z^\circ] \in \CH_1(Z^\circ)/2,
        $$
        which is non-zero by \Cref{prop:33hypers-Ch1}.
        Note $U_\eta$ is isomorphic to an open subscheme of $X'$ by \Cref{lem:double-cover-generic-fibre-smooth}.
        It suffices to show that the closures of $\Tilde{L}_{+} \cap U_\eta$ and $\Tilde{L}_{-} \cap U_\eta$ in $X'$ define the same (co)homology class over $\C$, assuming that $k(t,\nu,s) \subset \C$.
        This follows immediately from the definition of $\Tilde{L}_{+}$ and $\Tilde{L}_{-}$ in \eqref{eq:def-tildeL+-} together with the isomorphism
        $$
            \pi_\ast \colon H_{2}(X',\Z) \longrightarrow H_{2}(\CP^3 \times \CP^1,\Z),
        $$
        where $\pi \colon X' \to \CP^3 \times \CP^1$ is the double cover morphism, see e.g.\ \cite[Proposition 1.11]{Lanteri-Struppa}.
        Note we used here that the closure of $\Tilde{L}_{\pm} \cap U_\eta$ is smooth, which relies on the observation $f_2 = \psi(f'_2)$ for a polynomial $f'_2 \in k(t)[y_0,y_2,z_0,z_1]$ of bidegree $(3,3)$, see \Cref{lem:properties-f2}.
    \end{proof}

\end{document}